\documentclass[11pt,reqno]{amsart}
\usepackage[a4paper,margin=1in]{geometry}
\usepackage{amsmath,amssymb,amsthm,mathtools,bm}
\usepackage{microtype}
\usepackage{enumitem}
\usepackage{booktabs}
\usepackage[hidelinks]{hyperref}
\usepackage[nameinlink,noabbrev]{cleveref}
\usepackage{bbm}
\usepackage{tikz}
\usepackage{amsmath}
\usepackage{pgfplots}
\usepgfplotslibrary{groupplots}
\pgfplotsset{compat=1.18}

\newtheorem{theorem}{Theorem}[section]
\newtheorem{proposition}[theorem]{Proposition}
\newtheorem{lemma}[theorem]{Lemma}

\newtheorem{corollary}[theorem]{Corollary}
\newtheorem{remark}[theorem]{Remark}
\newtheorem{definition}[theorem]{Definition}

\newcommand{\T}{\text{T}}
\newcommand{\bC}{\mathbb{C}}

\newcommand{\cL}{\mathcal{L}}
\newcommand{\cM}{\mathcal{M}}
\newcommand{\cN}{\mathcal{N}}

\newcommand{\cQ}{\mathcal{Q}}
\newcommand{\cR}{\mathcal{R}}

\newcommand{\bE}{\mathbb{E}}

\newcommand{\cB}{\mathcal{B}}

\newcommand{\id}{\mathrm{id}}

\newcommand{\GNS}{\mathrm{GNS}}

\newcommand{\MLSI}{\mathrm{MLSI}}
\newcommand{\CMLSI}{\mathrm{CMLSI}}
\newcommand{\Fix}{\mathrm{Fix}}
\DeclareMathOperator{\spec}{spec}

\allowdisplaybreaks[2]

\title[Entropy contraction for bimodule quantum Markov semigroups]
{Entropy contraction for bimodule quantum Markov semigroups}

\author{Zhengwei Liu}
\address{Zhengwei Liu, Yau Mathematical Sciences Center and Department of Mathematics,
Tsinghua University, Beijing 100084, China;
\newline
Beijing Institute of Mathematical Sciences and Applications,
Beijing 101408, China}
\email{liuzhengwei@tsinghua.edu.cn}

\author{Jincheng Wan}
\address{Jincheng Wan, Qiuzhen College, Tsinghua University, Beijing, 100084, China}
\email{wanjc23@mails.tsinghua.edu.cn }

\author{Jinsong Wu}
\address{Jinsong Wu, Beijing Institute of Mathematical Sciences and Applications, Beijing, 101408, China}
\email{wjs@bimsa.cn}

\date{}

\begin{document}

\begin{abstract}
For a proper irreducible finite-index inclusion $\cN \subset \cM$ of finite
factors, every $\cN$-bimodule quantum Markov semigroup with fixed-point
algebra $\cN$ has a positive GNS spectral gap and satisfies the Complete
Modified Logarithmic Sobolev Inequality (CMLSI).
For a reducible inclusion, a trace-preserving semigroup of this kind
satisfies CMLSI exactly when its GNS spectral gap is positive, and in
both cases the gap gives a sharp upper bound on the optimal CMLSI constant,
while the gap divided by the logarithm of the Jones index gives the
optimal order of the lower bound.
Among reducible inclusions, the Jones indices that guarantee CMLSI for
every such trace-preserving semigroup are precisely those strictly between
$4$ and $9$, except for $\frac{7+3\sqrt{5}}{2}$ and $8$.
\end{abstract}
\maketitle

\section{Introduction}
In the Heisenberg picture, a quantum Markov semigroup describes the
evolution of observables in an open quantum system \cite{GKS1976,Lindblad1976}.
If the semigroup admits a faithful normal stationary state, its fixed
observables form a von Neumann subalgebra \(\cN\) of the observable
algebra \(\cM\) \cite{Frigerio1978}.
Given a proper finite-index inclusion \(\cN\subset\cM\) of finite factors, we
study trace-preserving \(\cN\)-bimodule quantum Markov semigroups on
\(\cM\) with fixed-point algebra \(\cN\), without assuming symmetry.

Subfactor theory, initiated by Jones \cite{Jones1983}, connects operator
algebras with low-dimensional topology, tensor categories, and mathematical
physics \cite{Jones2021Planar,PV2015,Bischoff2016}. Finite-index subfactors
describe quantum symmetries that include finite quantum groups and their
duals. In the planar algebra of a subfactor, rotation gives a Fourier
transform that generalizes the classical transform on finite abelian
groups \cite{Jones2021Planar,JLW2016}. In 2020, Jaffe, Jiang, Liu, Ren,
and Wu formulated a program of quantum Fourier analysis to study these
symmetries \cite{JJLRW2020} (see also
\cite{JLW2019Block,LPW2021,BGS2023Fourier,HLW2025Convolution}).
This Fourier transform also describes \(\cN\)-bimodule quantum channels
on \(\cM\) in terms of their Fourier multipliers \cite{HJLW2026}.
Wu and Zhao studied continuous-time semigroups of such channels and their
functional inequalities \cite{WZ2025}. Jiang, Wan, and Wu studied
relative entropy decay for bimodule KMS-symmetric quantum
Markov semigroups \cite{JWW2025}.

Gross established the connection between logarithmic Sobolev inequalities
and hypercontractivity of Markov semigroups \cite{Gross1975}. For finite
Markov chains, the Modified Logarithmic Sobolev Inequality (MLSI)
characterizes exponential decay of relative entropy \cite{BT2006}.
For the trace-preserving \(\cN\)-bimodule quantum Markov semigroups
\((\Phi_t)_{t\geq0}\) considered here, MLSI with constant \(\alpha>0\)
means that, for every normal state density \(\rho\) on \(\cM\),
\[
H\bigl(\Phi_t^*(\rho)\,\|\,\bE_{\cN}(\rho)\bigr)
\leq e^{-2\alpha t}\,H\bigl(\rho\,\|\,\bE_{\cN}(\rho)\bigr),
\qquad t\geq0.
\]
Here \(H\) denotes relative entropy, \(\Phi_t^*(\rho)\) is the density at
time \(t\), and \(\bE_{\cN}\) is the trace-preserving conditional
expectation onto \(\cN\). The Complete Modified
Logarithmic Sobolev Inequality (CMLSI) requires the same estimate, with
the same \(\alpha\), for every joint state density after tensoring both
\(\Phi_t^*\) and \(\bE_{\cN}\) with the identity on any finite auxiliary
von Neumann algebra with a faithful normal tracial state \cite{GJL2020}.
We denote the suprema of the admissible values of \(\alpha\) in MLSI and
CMLSI by \(\alpha_{\MLSI}\) and \(\alpha_{\CMLSI}\), respectively.
For either inequality, the optimal constant is zero if no positive value
is admissible.

For GNS-symmetric semigroups, lower bounds are known in
terms of the spectral gap and the complete index \cite{GR2022}, or a
finite return time in completely positive order \cite{GJLL2025}.
Other approaches use curvature \cite{BGJ2022,BGJ2023}, perturbation
\cite{JLR2023}, or conditional hyperboundedness \cite{GW2026Hyper}.
For primitive KMS-symmetric semigroups on matrix algebras, we proved
MLSI \cite{LWW2026}, and Wan and Wu obtained a quantum Cheeger inequality
\cite{WW2026Cheeger}. Gao and Guo studied complete
entropy decay beyond detailed balance for finite-dimensional semigroups
with a faithful asymptotic conditional expectation \cite{GG2026BKM,GG2026Tight}.

For an irreducible finite-index inclusion \(\cN\subset\cM\) of finite
factors, we prove in
Theorem~\ref{thm:irreducible-cmlsi} that every \(\cN\)-bimodule quantum
Markov semigroup with fixed-point algebra \(\cN\) preserves the trace,
has a strictly positive GNS spectral gap \(\lambda_{\GNS}\), and
satisfies \(\alpha_{\CMLSI}>0\).
Here \(\lambda_{\GNS}\) is the bottom of the spectrum of
\(\frac{\cL+\cL^*}{2}\) on \(L^2(\cM)\ominus L^2(\cN)\),
where \(\Phi_t=e^{-t\cL}\).
Writing \(\delta^2=[\cM:\cN]\) for the Jones index, we obtain
\[
\frac{\lambda_{\GNS}}{2\log\delta+2.382}
\leq \alpha_{\CMLSI}\leq\alpha_{\MLSI}\leq\lambda_{\GNS}.
\]
For each \(\delta^2\geq24\), we construct two semigroups on the same
irreducible inclusion of that index, both with \(\lambda_{\GNS}=1\).
One attains the upper bound, and the other shows that the lower bound
has optimal order as the index tends to infinity.

For a reducible finite-index inclusion \(\cN\subset\cM\) of finite
factors, we prove that a trace-preserving \(\cN\)-bimodule quantum Markov
semigroup with fixed-point algebra \(\cN\) satisfies
\(\alpha_{\CMLSI}>0\) if and only if \(\lambda_{\GNS}>0\).
In that case \(\alpha_{\CMLSI}\)
satisfies the same upper and lower bounds as in the irreducible case.
A different phenomenon in the reducible case is that \(\alpha_{\CMLSI}\) can
vanish. By Theorem~\ref{thm:zero-cmlsi-intermediate}, this occurs for
some such semigroup if and only if there are an intermediate von Neumann algebra
\(\cN\subsetneq\mathcal B\subsetneq\cM\) and a self-adjoint
\(h\in\cN'\cap\cM\) such that \(\mathcal B\cap\{h\}'=\cN\).
From this criterion we deduce in Theorem~\ref{thm:zero-cmlsi-indices}
that, among the Jones indices realized by reducible inclusions, those guaranteeing
\(\alpha_{\CMLSI}>0\) for every such semigroup on every reducible inclusion
of that index are precisely
\[
(4,9)\setminus\left\{\frac{7+3\sqrt5}{2},\,8\right\}.
\]

In Section~2, we recall CMLSI for bimodule quantum Markov semigroups
and bound its optimal constant from above by the GNS spectral gap.
In Section~3, we prove CMLSI for irreducible inclusions and show that the
upper bound is attained and the lower bound has optimal order as the
Jones index tends to infinity.
In Section~4, we extend the bounds to reducible inclusions and
determine which Jones indices guarantee CMLSI for every such semigroup.
In Section~\ref{sec:group-fusion-examples}, we estimate the CMLSI constant
for examples arising from dihedral groups, fusion categories, and compact
quantum groups.

\section*{Acknowledgements}

Zhengwei Liu was supported by the Beijing Natural Science Foundation Key Program
(Grant No.~Z220002) and the Beijing Natural Science Foundation
(Grant No.~Z221100002722017).
J.~Wu was supported by grants from the Beijing Institute of Mathematical Sciences
and Applications.
J.~Wu was supported by the National Natural Science Foundation of China
(Grant No.~12371124).

\section{Preliminaries}
Throughout the paper, we consider a unital finite-index inclusion
\(\cN\subset\cM\) of finite factors and write \(\tau\) for the faithful
normal tracial state on \(\cM\). For \(1\leq p<\infty\), let \(L^p(\cM,\tau)\),
or simply \(L^p(\cM)\), be the completion of \(\cM\) in the norm
\(\|x\|_p=\tau(|x|^p)^{\frac{1}{p}}\). The Gelfand--Naimark--Segal
(GNS) Hilbert space \(L^2(\cM)\) has inner product
\(\langle x,y\rangle=\tau(x^*y)\) and cyclic and separating trace
vector \(\Omega\).

We write \(\delta^2=[\cM:\cN]=\dim_{\cN}L^2(\cM)\) for the Jones
index and assume \(\delta^2>1\). The inclusion is called
\emph{irreducible} if \(\cN'\cap\cM=\mathbb C1\), and \emph{reducible}
otherwise.
If \(\cN\) is a matrix factor, finite index forces \(L^2(\cM)\) to be
finite-dimensional. In this case the inclusion is unitarily equivalent to
\[
M_n(\mathbb C)\otimes 1_k\subset M_n(\mathbb C)\otimes M_k(\mathbb C).
\]
Its Jones index is \(k^2\) and its relative commutant is
\(1_n\otimes M_k(\mathbb C)\) \cite[Example~6.5(1)]{PP1986}. Since
\(k^2>1\), the inclusion is reducible.
In the remaining case both factors are of type \(\mathrm{II}_1\).
Jones \cite{Jones1983} proved that the possible finite indices in this case are precisely
\begin{equation}\label{eq: Jones index}
\left\{ 4\cos^2\!\left(\frac{\pi}{n}\right)
\,\middle|\, n = 3,4,\ldots \right\}
\cup [4,\infty).
\end{equation}
Moreover, every value in this set is realized by a subfactor of the hyperfinite
\(\mathrm{II}_1\) factor \(\cR\).

Let \(e_{\cN}\) be the Jones projection from \(L^2(\cM)\)
onto the Hilbert subspace \(L^2(\cN)\). We denote by \(\bE_{\cN}\) the
trace-preserving conditional expectation from \(\cM\) onto \(\cN\).
Then \(e_{\cN}xe_{\cN}=\bE_{\cN}(x)e_{\cN}\) for all \(x\in\cM\).
Let \(\cM_1=\langle\cM,e_{\cN}\rangle\) be the von Neumann algebra on
\(L^2(\cM)\) generated by \(\cM\) and \(e_{\cN}\). Equivalently,
\(\cM_1\) is the commutant of the right action of \(\cN\) on \(L^2(\cM)\).
This is the basic construction \cite{Jones1983} for the inclusion
\(\cN \subset \cM\).

A normal, unital, completely positive map
\(\Phi\colon \cM\to\cM\) is called an
\emph{\(\cN\)-\(\cN\) bimodule quantum channel} \cite[Section~2.1]{HJLW2026} if
\[
\Phi(axb)=a\,\Phi(x)\,b
\qquad \text{for all } a,b\in\cN \text{ and } x\in\cM.
\]

A family \((\Phi_t)_{t\geq 0}\) of such channels is called an
\emph{\(\cN\)-\(\cN\) bimodule quantum Markov semigroup} \cite[Definition~5.1]{WZ2025} if
\[
\Phi_0=\mathrm{id}_{\cM}
\qquad\text{and}\qquad
\Phi_{s+t}=\Phi_s\circ\Phi_t
\quad \text{for all } s,t\geq 0,
\]
and, for each \(x\in\cM\), the map \(t\mapsto\Phi_t(x)\) is continuous
in the weak\(^*\) topology of \(\cM\).

Since $\cN\subset\cM$ has finite Jones index, $(\Phi_t)_{t\geq0}$
is uniformly continuous by \cite[Proposition~5.2]{WZ2025}. Thus there
is a unique bounded generator $\cL$ on $\cM$ such that
$\Phi_t=e^{-t\cL}$ for all $t\geq0$. The common fixed-point space of
the semigroup is
\[
\Fix(\Phi):=\bigcap_{t\geq0}\ker(\mathrm{id}_{\cM}-\Phi_t)
=\ker(\cL|_{\cM}).
\]
Unitality and bimodularity give $\cN\subseteq\Fix(\Phi)$. Throughout
the paper we assume $\Fix(\Phi)=\cN$.

The proof of \cite[Proposition~5.2]{WZ2025} also gives bounded
extensions of $\Phi_t$ and $\cL$ to $L^2(\cM)$, where
$\Phi_t=e^{-t\cL}$. We denote their Hilbert space adjoints by $\Phi_t^*$
and $\cL^*$, so $\Phi_t^*=e^{-t\cL^*}$. On trace densities, $\Phi_t^*$
denotes the preadjoint on $L^1(\cM,\tau)$, characterized by
\[
\tau\bigl(\Phi_t^*(\rho)x\bigr)=\tau\bigl(\rho\,\Phi_t(x)\bigr),
\qquad \rho\in L^1(\cM,\tau),\quad x\in\cM.
\]
The two adjoints agree on $L^2(\cM,\tau)\subset L^1(\cM,\tau)$.
Since $\bE_{\cN}$ is self-adjoint for the trace pairing, its preadjoint
agrees with its $L^1$-extension, also denoted by $\bE_{\cN}$. The same
convention applies to $\bE_{\cN}\otimes\mathrm{id}_{\cQ}$ for any finite
tracial auxiliary algebra $\cQ$.

Whenever $(\Phi_t)_{t\geq0}$ preserves $\tau$, bimodularity gives
$\tau(a^*\Phi_t(x))=\tau(\Phi_t(a^*x))=\tau(a^*x)$ for $a\in\cN$ and
$x\in\cM$. Thus both $\Phi_t$ and $\Phi_t^*$ fix $L^2(\cN)$ pointwise,
and its orthogonal complement is invariant under $\cL$ and $\cL^*$.
We define the GNS spectral gap $\lambda_{\GNS}$ as the bottom of the
spectrum of the self-adjoint part of $\cL$ on this orthogonal complement.
By the variational principle,
\begin{equation}\label{eq:real generator spectral gap}
\lambda_{\GNS} :=
\inf_{\substack{\xi\in L^2(\cM)\ominus L^2(\cN)\\ \xi\neq 0}}
\frac{\operatorname{Re}\langle \xi,\cL\xi\rangle}{\|\xi\|_2^2}
=\inf\spec\!\left(
\left.\frac{\cL+\cL^*}{2}\right|_{L^2(\cM)\ominus L^2(\cN)}
\right).
\end{equation}

Let \(H(\cdot\|\cdot)\) denote the Umegaki relative entropy.

\begin{definition}
We say that \((\Phi_t)_{t\geq 0}\) satisfies the
\emph{Modified Logarithmic Sobolev Inequality} $(\MLSI)$ with constant
\(\alpha>0\) if, for every \(t\geq 0\) and every normal state density
\(\rho\) on \(\cM\),
\begin{equation}\label{eq: MLSI}
H\bigl(\Phi_t^{*}(\rho)\,\|\,\bE_{\cN}(\rho)\bigr)
\leq e^{-2\alpha t}\,
H\bigl(\rho\,\|\,\bE_{\cN}(\rho)\bigr).
\end{equation}
We denote the optimal constant by \(\alpha_{\MLSI}\).

We say that \((\Phi_t)_{t\geq 0}\) satisfies the
\emph{Complete Modified Logarithmic Sobolev Inequality} $(\CMLSI)$
with constant \(\alpha>0\) if, for every finite von Neumann algebra
\(\cQ\) equipped with a faithful normal tracial state, every \(t\geq 0\),
and every normal state density \(\rho\) on \(\cM\bar\otimes \cQ\)
with respect to the product trace,
\begin{equation}\label{eq: cMLSI}
H\bigl((\Phi_t^{*}\otimes\mathrm{id}_{\cQ})(\rho)
\,\big\|\,(\bE_{\cN}\otimes\mathrm{id}_{\cQ})(\rho)\bigr)
\leq e^{-2\alpha t}\,
H\bigl(\rho\,\big\|\,(\bE_{\cN}\otimes\mathrm{id}_{\cQ})(\rho)\bigr).
\end{equation}
We denote the optimal constant, uniform over all such \(\cQ\), by
\(\alpha_{\CMLSI}\). For each inequality, we set the optimal constant
equal to zero if no positive rate is admissible.
\end{definition}

For a bounded state density $\rho\in\cM$ satisfying $\rho\geq c1$
for some $c>0$, we define its entropy production relative to $\cN$ by
\begin{equation}\label{eq:entropy production}
\mathcal I_{\cL}(\rho)
:=
-\left.\frac{d}{dt}\right|_{t=0^+}
H\bigl(\Phi_t^*(\rho)\,\|\,\bE_{\cN}(\rho)\bigr)
=
\tau\bigl(\cL^*(\rho)\log\rho\bigr).
\end{equation}
The two sides of \eqref{eq: MLSI} agree at $t=0$. Taking right
derivatives gives
\begin{equation}\label{eq:relative entropy and fisher information}
2\alpha H(\rho\|\bE_{\cN}(\rho))\leq\mathcal I_{\cL}(\rho)
\end{equation}
for every admissible rate $\alpha$. When $(\Phi_t)_{t\geq0}$ preserves
$\tau$, the rate zero is admissible by data processing, since $\Phi_t^*$
fixes $\cN$ pointwise.

\begin{lemma}\label{lem:entropy-linearization}
Suppose that $(\Phi_t)_{t\geq0}$ preserves $\tau$.
Let $0 \not=x=x^*\in\cM$ satisfy $\bE_{\cN}(x)=0$, and set
$\rho_\varepsilon=1+\varepsilon x$ for sufficiently small real
$\varepsilon$. Then, as $\varepsilon\to0$,
\begin{align}
H\bigl(\rho_\varepsilon\,\|\,\bE_{\cN}(\rho_\varepsilon)\bigr)
&=
\frac{\varepsilon^2}{2}\|x\|_2^2+O(\varepsilon^3), \label{eq:relative entropy expansion}\\
\mathcal I_{\cL}(\rho_\varepsilon)
&=
\varepsilon^2\operatorname{Re}\langle x,\cL x\rangle
+O(\varepsilon^3).\label{eq: entropy production expansion}
\end{align}
Consequently, the optimal constants satisfy
\begin{equation}\label{eq: CMLSI upper bound}
\alpha_{\CMLSI}\leq \alpha_{\MLSI}\leq \lambda_{\GNS}.
\end{equation}
\end{lemma}

\begin{proof}
Since $\bE_{\cN}(x)=0$, we have $\tau(x)=0$ and $\bE_{\cN}(\rho_\varepsilon)=1$.
Thus $\rho_\varepsilon$ is a state density for sufficiently small $|\varepsilon|$.
Trace preservation gives $\cL^*(1)=0$, so
\[
H(\rho_\varepsilon\|1)=\tau(\rho_\varepsilon\log\rho_\varepsilon),
\qquad
\mathcal I_{\cL}(\rho_\varepsilon)=\varepsilon\tau(\cL^*(x)\log\rho_\varepsilon).
\]
Expanding $\log(1+\varepsilon x)=\varepsilon x-\frac{\varepsilon^2x^2}{2}
+O(\varepsilon^3)$ in operator norm and using $\tau(x)=0$ gives
\[
H(\rho_\varepsilon\|1)=\frac{\varepsilon^2}{2}\tau(x^2)+O(\varepsilon^3),
\qquad
\mathcal I_{\cL}(\rho_\varepsilon)
=\varepsilon^2\tau(\cL^*(x)x)+O(\varepsilon^3).
\]
By the trace pairing, $\tau(\cL^*(x)x)=\tau(x\cL(x))$.
This number is real by traciality, since $x$ and $\cL(x)$ are self-adjoint.
It therefore equals $\operatorname{Re}\langle x,\cL x\rangle$.
Comparing the coefficients of $\varepsilon^2$ in
\eqref{eq:relative entropy and fisher information} yields
\[
\alpha\|x\|_2^2\leq\operatorname{Re}\langle x,\cL x\rangle.
\]

For $y=a+ib\in\ker\bE_{\cN}$ with $a,b$ self-adjoint, both $a$ and $b$
lie in $\ker\bE_{\cN}$. By traciality and the fact that $\cL$ preserves
adjoints, adding their inequalities gives
$\alpha\|y\|_2^2\leq\operatorname{Re}\langle y,\cL y\rangle$.
Since $(\ker\bE_{\cN})\Omega=(1-e_{\cN})\cM\Omega$ is dense in
$L^2(\cM)\ominus L^2(\cN)$ and $\cL$ is bounded on $L^2(\cM)$,
\eqref{eq:real generator spectral gap} gives $\alpha\leq\lambda_{\GNS}$.
Taking the supremum over $\alpha$ gives $\alpha_{\MLSI}\leq\lambda_{\GNS}$,
and taking $\cQ=\mathbb C$ in \eqref{eq: cMLSI} gives $\alpha_{\CMLSI}\leq\alpha_{\MLSI}$.
\end{proof}

For the second-order expansion of relative entropy at a general
invertible density, we use the logarithmic-mean operator. Let
$\sigma\in\cM$ be a state density satisfying $\sigma\geq c1$ for
some $c>0$. The logarithmic-mean operator $\mathbf{K}_\sigma$ on
$L^2(\cM,\tau)$ is defined by
\[
\mathbf{K}_\sigma(X)
=\int_0^1 \sigma^s X \sigma^{1-s}\,ds.
\]
Its inverse agrees on $\cM$ with the Fr\'echet derivative of the
operator logarithm at $\sigma$ and is given by
\[
\mathbf{K}_\sigma^{-1}(X)
=\int_0^\infty
(\sigma+s1)^{-1}X(\sigma+s1)^{-1}\,ds,\quad X \in L^2(\cM,\tau).
\]
We use the same notation on $\cM\bar\otimes\mathcal Q$ with respect
to the product trace.

Let $\rho,\sigma\in\cM$ be state densities with $\rho,\sigma\geq c1$
for some $c>0$. Their relative entropy admits the integral representation
\[
H(\rho\Vert\sigma)
=\int_0^1 (1-s)\,
\bigl\|\mathbf{K}_{(1-s)\sigma+s\rho}^{-\frac{1}{2}}(\rho-\sigma)\bigr\|_2^2
\,ds
\]
by \cite[Eq.~(2.5)]{GJLL2025}. 
For $C>1$, define
\begin{equation}\label{eq: kappa defn}
\kappa(C):=\frac{C\log C-C+1}{(C-1)^2}.
\end{equation}
If $\rho\leq C\sigma$, then
\begin{equation}\label{eq:entropy-quadratic-comparison}
H(\rho\Vert\sigma)
\geq \kappa(C)\,
\bigl\|\mathbf{K}_\sigma^{-\frac{1}{2}}(\rho-\sigma)\bigr\|_2^2.
\end{equation}
Indeed, since $(1-s)\sigma+s\rho\leq (1+s(C-1))\sigma$, the order
comparison for the quadratic form gives
\[
\bigl\|\mathbf{K}_{(1-s)\sigma+s\rho}^{-\frac{1}{2}}(\rho-\sigma)\bigr\|_2^2
\geq
\frac{\bigl\|\mathbf{K}_\sigma^{-\frac{1}{2}}(\rho-\sigma)\bigr\|_2^2}
{1+s(C-1)}.
\]
Substituting this bound into the integral representation and using
\[
\int_0^1\frac{1-s}{1+s(C-1)}\,ds
=\frac{C\log C-C+1}{(C-1)^2}
\]
yields \eqref{eq:entropy-quadratic-comparison}, as in
\cite[Eq.~(2.6)]{GJLL2025}.

\section{CMLSI for Irreducible Finite-Index Inclusions of Finite Factors}
Throughout this section, we consider an irreducible finite-index inclusion
\(\cN\subset\cM\) of finite factors. Since an inclusion of matrix factors
with index greater than one is reducible, both factors here are of type
\(\mathrm{II}_1\).
Under this assumption, we establish the CMLSI for \(\cN\)-\(\cN\)
bimodule quantum Markov semigroups on \(\cM\) and give two-sided bounds on the
optimal constant \(\alpha_{\CMLSI}\).

\begin{lemma}\label{lem:bistochastic-bimodule}
For every $t\geq 0$, both $\Phi_t$ and $\Phi_t^*$ are trace-preserving
$\cN$-$\cN$ bimodule quantum channels on $\cM$ and fix $\cN$
pointwise. Moreover,
\[
\bE_{\cN}\Phi_t=\Phi_t \bE_{\cN}
=\bE_{\cN}\Phi_t^*=\Phi_t^*\bE_{\cN}=\bE_{\cN}.
\]
These identities
take the following form on $L^2(\cM)$:
\[
e_{\cN}\Phi_t=\Phi_t e_{\cN}=e_{\cN}\Phi_t^*=\Phi_t^*e_{\cN}=e_{\cN}.
\]
\end{lemma}

\begin{proof}
By bimodularity of $\Phi_t$ and the trace pairing,
\[
\Phi_t^*(a\rho b)=a\Phi_t^*(\rho)b,
\qquad a,b\in\cN,\quad \rho\in L^1(\cM,\tau).
\]
In particular, $\Phi_t^*(1)$ commutes with $\cN$ and is therefore
affiliated with $\cN'\cap\cM=\mathbb{C}1$. 
By the spectral theorem, the positive operator $\Phi_t^*(1)$ is a
scalar multiple of the identity. Since $\tau(\Phi_t^*(1))=\tau(\Phi_t(1))=1$,
we obtain $\Phi_t^*(1)=1$.
Thus $\Phi_t$ preserves $\tau$. Its trace adjoint $\Phi_t^*$ is
therefore a normal unital completely positive map on $\cM$, and it
preserves $\tau$ because $\Phi_t(1)=1$.

By unitality and bimodularity, both maps fix $\cN$ pointwise. Hence
$\Phi_t \bE_{\cN}=\Phi_t^*\bE_{\cN}=\bE_{\cN}$. Taking adjoints and using
$\bE_{\cN}^*=\bE_{\cN}$ gives the remaining identities.
\end{proof}

\begin{remark}\label{remark: MLSI upper bound}
For an irreducible finite-index inclusion $\cN\subset\cM$ of finite factors,
Lemma~\ref{lem:bistochastic-bimodule} shows that $(\Phi_t)_{t\geq 0}$
preserves $\tau$. Hence Lemma~\ref{lem:entropy-linearization} gives
$\alpha_{\CMLSI}\leq\alpha_{\MLSI}\leq\lambda_{\GNS}$.
\end{remark}

\begin{lemma}\label{lem:poisson}
The kernel of $\frac{\cL+\cL^*}{2}$ is $L^2(\cN)$, and its spectral gap
$\lambda_{\GNS}$ on $L^2(\cM)\ominus L^2(\cN)$ is strictly positive.
Moreover, for every finite von Neumann algebra $\cQ$ equipped with
a faithful normal tracial state and every $t\geq 0$,
\begin{equation}\label{eq:contraction}
\bigl\|(\Phi_t^*-e_{\cN})\otimes\mathrm{id}_{\cQ}\bigr\|_{2\to 2}
\leq e^{-\lambda_{\GNS} t}.
\end{equation}
\end{lemma}

\begin{proof}
By \cite[Proposition~5.7 and Remark~5.8]{WZ2025}, irreducibility gives
\[
\cL(x)=\Psi(1)x-\Psi(x),\qquad x\in\cM,
\]
for a normal completely positive $\cN$-bimodule map $\Psi$ on $\cM$.
By bimodularity, $\Psi(1)\in\cN'\cap\cM=\bC 1$, so $\Psi(1)=a1$ for
some $a\geq0$. If $a=0$, then $0\leq\Psi(x)\leq\|x\|\Psi(1)=0$
for every $x\in\cM_+$.
Thus $\Psi=0$ and hence $\cL=0$. This would give
$\Phi_t=\mathrm{id}_{\cM}$ for all $t\geq 0$, contradicting
$\operatorname{Fix}(\Phi)=\cN\subsetneq\cM$.
Hence $a>0$ and $a^{-1}\Psi$ is a $\cN$-$\cN$ bimodule quantum channel.
Since $\Phi_t$ preserves $\tau$, we have $\tau\circ\cL=0$, so
$\tau(\Psi(x))=a\tau(x)$ for every $x\in\cM$.
Thus $a^{-1}\Psi$ preserves $\tau$ and is a contraction on $L^2(\cM)$
by the Kadison--Schwarz inequality.
Consequently,
\[
\left\|x-\frac{\cL x}{a}\right\|_2^2
=\left\|\frac{\Psi(x)}{a}\right\|_2^2
\leq\|x\|_2^2,
\]
which yields
\[
\|\cL x\|_2^2
\leq 2a\operatorname{Re}\langle x,\cL x\rangle,
\qquad x\in L^2(\cM).
\]
It follows that $\frac{\cL+\cL^*}{2}$ is positive and has the same kernel
as $\cL$.


By Lemma~\ref{lem:bistochastic-bimodule}, the adjoint semigroup is also
a bimodule quantum Markov semigroup on $\cM$. Its generator maps $\cM$
into itself by \cite[Proposition~5.2]{WZ2025}. Thus the bounded
operators $\cL$ and $\cL^*$ on $L^2(\cM)$ both preserve $\cM\Omega$.
By bimodularity they commute with the left and right actions of $\cN$.
Since $\cM_1$ is the commutant of the right action, both operators
belong to $\cN'\cap\cM_1$. This algebra is finite-dimensional by
finite index, so the spectral projection at zero of $\frac{\cL+\cL^*}{2}$
is a polynomial in that operator and preserves $\cM\Omega$.
Since $\frac{\cL+\cL^*}{2}$ and $\cL$ have the same kernel, the image of
$\cM\Omega$ under this projection is $(\ker(\cL|_{\cM}))\Omega=\cN\Omega$.
By density, its range on $L^2(\cM)$ is $L^2(\cN)$. Thus $\frac{\cL+\cL^*}{2}$ is positive
with finite spectrum and kernel $L^2(\cN)$, so $\lambda_{\GNS}>0$.

Finally, if $\xi \in L^2(\cM)\ominus L^2(\cN)$, then
$e_{\cN}\Phi_t^*(\xi)=e_{\cN}(\xi)=0$ by Lemma~\ref{lem:bistochastic-bimodule}. Then
\[
\frac{d}{dt}\|\Phi_t^*(\xi)\|_2^2
=-2\operatorname{Re}
\langle\Phi_t^*(\xi),\cL^*\Phi_t^*(\xi)\rangle
\leq -2\lambda_{\GNS}\|\Phi_t^*(\xi)\|_2^2.
\]
Since $\Phi_t^*$ fixes $L^2(\cN)$ pointwise, integration gives
$\|\Phi_t^*-e_{\cN}\|_{2\to 2}\leq e^{-\lambda_{\GNS} t}$.
Tensoring with the identity on $L^2(\cQ)$ preserves this operator
norm, which proves \eqref{eq:contraction}.
\end{proof}

Fix a finite von Neumann algebra $\mathcal Q$ equipped with a faithful
normal tracial state. We first consider a bounded state density
$\rho\in\cM\bar\otimes\mathcal Q$ satisfying $\rho\geq c1$ for some
$c>0$. 
Set
\[
\sigma=(\bE_{\cN}\otimes\mathrm{id}_{\mathcal Q})(\rho) \in\cN\bar\otimes\mathcal Q.
\]
Since $\sigma\geq c1$ belongs to $\cN\bar\otimes\cQ$, so does its
resolvent $(\sigma+s1)^{-1}$ for every $s\geq0$. A bounded
$(\cN\bar\otimes\cQ)$-bimodule map on $L^2(\cM\bar\otimes\cQ)$
commutes with both left and right multiplication by each such resolvent.
By the integral formula, it commutes with $\mathbf K_\sigma^{-1}$,
and by functional calculus it commutes with $\mathbf K_\sigma^{-\frac{1}{2}}$.
In particular, since
$(\bE_{\cN}\otimes\mathrm{id}_{\mathcal Q})(\rho-\sigma)=0$, we have 
$(\bE_{\cN}\otimes\mathrm{id}_{\mathcal Q})
\bigl(\mathbf{K}_\sigma^{-\frac{1}{2}}(\rho-\sigma)\bigr)=0$.

\begin{lemma}\label{lem:log-tangent}
Let $\rho$ and $\sigma$ be as above, and let $\Phi$ be a trace-preserving
$(\cN\bar\otimes\cQ)$-bimodule quantum channel on $\cM\bar\otimes\cQ$.
Suppose that
\[
\bigl\|\Phi-e_{\cN}\otimes\mathrm{id}_{\cQ}\bigr\|_{2\to2}\leq r.
\]
Then
\begin{equation}\label{eq:log-tangent}
H(\rho\Vert\Phi(\rho))
\geq H(\rho\Vert\sigma)
-r\bigl\|\mathbf K_\sigma^{-\frac{1}{2}}(\rho-\sigma)\bigr\|_2^2\geq \left(1-\frac{r}{\kappa(\delta^2)}\right)H(\rho\Vert\sigma).
\end{equation}
\end{lemma}

\begin{proof}
Since $\Phi$ is unital and $\rho\geq c1$, we have $\Phi(\rho)\geq c1$.
By operator concavity of the logarithm, for every $0<s<1$ we have
\[
\log\bigl((1-s)\sigma+s\Phi(\rho)\bigr)
\geq (1-s)\log\sigma+s\log\Phi(\rho).
\]
Subtracting $\log\sigma$ from both sides, dividing by $s$, and letting
$s\downarrow0$, we obtain
\[
\log\Phi(\rho)-\log\sigma
\leq \mathbf{K}_\sigma^{-1}\bigl(\Phi(\rho)-\sigma\bigr).
\]
Since $\mathbf K_\sigma^{-1}$ is self-adjoint,
$\mathbf K_\sigma^{-1}(\sigma)=1$, and $\Phi$ preserves the trace,
$\bigl\langle \sigma,
\mathbf K_\sigma^{-1}\bigl(\Phi(\rho)-\sigma\bigr)\bigr\rangle
=\bigl\langle 1,\Phi(\rho)-\sigma\bigr\rangle=0$.
Moreover, $\Phi$ fixes $\sigma$ and commutes with
$\mathbf K_\sigma^{-\frac{1}{2}}$ by bimodularity. Hence
\begin{align*}
H(\rho\Vert\sigma)-H(\rho\Vert\Phi(\rho))
&=\bigl\langle\rho,\log\Phi(\rho)-\log\sigma\bigr\rangle\\
&\leq \bigl\langle\rho-\sigma,
\mathbf K_\sigma^{-1}\bigl(\Phi(\rho)-\sigma\bigr)
\bigr\rangle\\
&=\bigl\langle \mathbf K_\sigma^{-\frac{1}{2}}(\rho-\sigma),
\Phi\bigl(\mathbf K_\sigma^{-\frac{1}{2}}(\rho-\sigma)\bigr)
\bigr\rangle\\
&\leq r\bigl\|\mathbf K_\sigma^{-\frac{1}{2}}(\rho-\sigma)\bigr\|_2^2.
\end{align*}

For the second inequality, every matrix amplification of
$\cN\subset\cM$ has Jones index $\delta^2$. Thus the
Pimsner--Popa inequality \cite[Theorem~2.2]{PP1986}, applied at
each matrix level, implies that
$\delta^2\bE_{\cN}-\mathrm{id}_{\cM}$ is completely positive.
Tensoring with $\mathrm{id}_{\cQ}$ gives
\[
\rho\leq\delta^2(\bE_{\cN}\otimes\mathrm{id}_{\cQ})(\rho)
=\delta^2\sigma.
\]
By \eqref{eq:entropy-quadratic-comparison} with $C=\delta^2$,
\[
H(\rho\Vert\sigma)
\geq \kappa(\delta^2)
\bigl\|\mathbf K_\sigma^{-\frac{1}{2}}(\rho-\sigma)\bigr\|_2^2.
\]
Combining this estimate with the first inequality completes the proof.
\end{proof}

For each $C>1$, let $\eta(C)>1$ be the unique solution of
\begin{equation}\label{defn: etaC}
\eta(C)-1-\log \eta(C)=\log\!\left(\frac{1}{\kappa(C)}\right),
\end{equation}
where $\kappa(C)$ is defined in \eqref{eq: kappa defn}.
Its integral representation gives $0<\kappa(C)<\frac{1}{2}$, and
$u\mapsto u-1-\log u$ increases strictly from $0$ to $\infty$ on
$(1,\infty)$.

\begin{theorem}\label{thm:irreducible-cmlsi}
Consider an irreducible finite-index inclusion $\cN\subset\cM$ of finite
factors with Jones index $\delta^2>1$, and let $(\Phi_t)_{t\geq0}$ be an
$\cN$-bimodule quantum Markov semigroup on $\cM$ with fixed-point algebra $\cN$.
Then its GNS spectral gap $\lambda_{\GNS}$ is strictly positive, and
\begin{equation}\label{eq:CMLSI bounds}
\frac{\lambda_{\GNS}}{2\log\delta+2.382}
\leq \frac{\lambda_{\GNS}}{\eta(\delta^2)}
\leq \alpha_{\CMLSI}
\leq \alpha_{\MLSI}
\leq \lambda_{\GNS}.
\end{equation}
\end{theorem}

\begin{proof}
The positivity of $\lambda_{\GNS}$ follows from Lemma~\ref{lem:poisson},
and Remark~\ref{remark: MLSI upper bound} gives
$\alpha_{\CMLSI}\leq\alpha_{\MLSI}\leq\lambda_{\GNS}$.
It remains to prove the lower bound.

Fix a finite von Neumann algebra $\cQ$ equipped with a faithful
normal tracial state. First let $\rho\in\cM\bar\otimes\cQ$ be a
state density satisfying $\rho\geq c1$ for some $c>0$, and set
$\sigma=(\bE_{\cN}\otimes\mathrm{id}_{\cQ})(\rho)$.
Fix $t>0$ and an integer $n\geq1$, and take
\[
s=\frac{t}{n},
\qquad
m=\left\lceil\frac{\eta(\delta^2)-1}{2\lambda_{\GNS} s}\right\rceil.
\]
By Lemma~\ref{lem:bistochastic-bimodule}, both $\Phi_s$ and
$\Phi_s^*$ fix $L^2(\cN)$ pointwise and leave its orthogonal
complement invariant. Hence, for every integer $k\geq1$,
\eqref{eq:contraction} gives
\begin{equation}\label{eq:symmetrized-channel-powers}
\bigl\|\bigl((\Phi_s\Phi_s^*)^k-e_{\cN}\bigr)
\otimes\mathrm{id}_{\cQ}\bigr\|_{2\to2}
=\|\Phi_s^*-e_{\cN}\|_{2\to2}^{2k}
\leq e^{-2\lambda_{\GNS} sk}.
\end{equation}
Taking $k=m$ and applying Lemma~\ref{lem:log-tangent} to the trace-preserving
bimodule quantum channel
$(\Phi_s\Phi_s^*)^m\otimes\mathrm{id}_{\cQ}$, we obtain
\begin{equation}\label{eq:relative entropy phi1}
H\bigl(\rho\Vert
((\Phi_s\Phi_s^*)^m\otimes\mathrm{id}_{\cQ})(\rho)\bigr)
\geq
\left(1-\frac{e^{-2\lambda_{\GNS} sm}}{\kappa(\delta^2)}\right)
H(\rho\Vert\sigma).
\end{equation}

By Lemma~\ref{lem:bistochastic-bimodule},
$\Phi_s^*\otimes\mathrm{id}_{\cQ}$ is a trace-preserving quantum
channel on $\cM\bar\otimes\cQ$. For every bounded invertible state density
$\omega$, the entropy difference lemma \cite[Lemma~2.1]{GJLL2025} gives
\[
\begin{aligned}
&H\bigl(\rho\Vert
((\Phi_s\Phi_s^*)\otimes\mathrm{id}_{\cQ})(\omega)\bigr)
-H(\rho\Vert\omega)\\
\leq & H(\rho\Vert 1)
-H\bigl((\Phi_s^*\otimes\mathrm{id}_{\cQ})(\rho)\Vert 1\bigr)\\
=& H(\rho\Vert\sigma)
-H\bigl((\Phi_s^*\otimes\mathrm{id}_{\cQ})(\rho)\Vert\sigma\bigr).
\end{aligned}
\]
The last equality uses the fact that $\Phi_s\otimes\mathrm{id}_{\cQ}$
fixes $\log\sigma\in\cN\bar\otimes\cQ$. Take
$\omega=((\Phi_s\Phi_s^*)^j\otimes\mathrm{id}_{\cQ})(\rho)$ and sum
over $j=0,\ldots,m-1$. The left-hand side telescopes, with initial
term $H(\rho\Vert\rho)=0$, and we obtain
\begin{equation}\label{eq:relative entropy phi2}
H\bigl(\rho\Vert
((\Phi_s\Phi_s^*)^m\otimes\mathrm{id}_{\cQ})(\rho)\bigr)
\leq m\Bigl[
H(\rho\Vert\sigma)
-H\bigl((\Phi_s^*\otimes\mathrm{id}_{\cQ})(\rho)\Vert\sigma\bigr)
\Bigr].
\end{equation}

By the choice of $m$ and the defining equation for $\eta(\delta^2)$,
\[
\frac{e^{-2\lambda_{\GNS} sm}}{\kappa(\delta^2)}
\leq\frac{e^{1-\eta(\delta^2)}}{\kappa(\delta^2)}
=\frac{1}{\eta(\delta^2)}.
\]
Thus \eqref{eq:relative entropy phi1} bounds the left-hand side of
\eqref{eq:relative entropy phi2} below by
$\left(1-\frac{1}{\eta(\delta^2)}\right)H(\rho\Vert\sigma)$. Dividing by $m$ and
rearranging gives
\[
H\bigl((\Phi_s^*\otimes\mathrm{id}_{\cQ})(\rho)\Vert\sigma\bigr)
\leq
\left(1-\frac{1-\frac{1}{\eta(\delta^2)}}{m}\right)H(\rho\Vert\sigma).
\]
At each time step the density remains bounded below by $c1$ and
its conditional expectation remains $\sigma$. We may therefore
iterate the last inequality $n$ times. Since $ns=t$, this gives
\[
H\bigl((\Phi_t^*\otimes\mathrm{id}_{\cQ})(\rho)\Vert\sigma\bigr)
\leq
\left(1-\frac{1-\frac{1}{\eta(\delta^2)}}{m}\right)^n H(\rho\Vert\sigma).
\]
Since $s=\frac{t}{n}$, the choice of $m$ gives
$\frac{m}{n}\to\frac{\eta(\delta^2)-1}{2\lambda_{\GNS} t}$. Hence
\[
n\log\left(1-\frac{1-\frac{1}{\eta(\delta^2)}}{m}\right)
\longrightarrow -\frac{2\lambda_{\GNS} t}{\eta(\delta^2)}.
\]
Passing to the limit gives
\begin{equation}\label{eq: CMLSI for bounded operator}
H\bigl((\Phi_t^*\otimes\mathrm{id}_{\cQ})(\rho)\Vert\sigma\bigr)
\leq
e^{-\frac{2\lambda_{\GNS} t}{\eta(\delta^2)}}H(\rho\Vert\sigma).
\end{equation}

Now let $\rho$ be an arbitrary normal state density, set
$\sigma=(\bE_{\cN}\otimes\mathrm{id}_{\cQ})(\rho)$, and let $\tau$
denote the product trace. For each integer $j\geq2$, let
$p_j=\mathbf{1}_{[0,j]}(\sigma)$ be the spectral projection of $\sigma$ and set
\[
a_j=\sqrt{1-j^{-1}}\,p_j,\qquad
c_j=\tau\bigl((1-a_j^2)\rho\bigr),\qquad
\rho_j=a_j\rho a_j+c_j1.
\]
The amplified Pimsner--Popa inequality $\rho\leq\delta^2\sigma$
extends to positive $L^1$ elements by truncation. Compressing by $p_j$ gives
\[
a_j\rho a_j=(1-j^{-1})p_j\rho p_j
\leq (1-j^{-1})\delta^2 p_j\sigma p_j\leq\delta^2j\,p_j.
\]
Since $1-a_j^2=(1-p_j)+j^{-1}p_j$ lies between $j^{-1}1$ and $1$,
we have $j^{-1}\leq c_j\leq1$. Thus
\[
j^{-1}1\leq\rho_j\leq(\delta^2j+1)1.
\]
As $p_j\uparrow1$, we have $a_j^2\uparrow1$, so normality of the
state with density $\rho$ gives $c_j\to0$. By H\"older's inequality and
$(1-a_j)^2\leq1-a_j^2$,
\[
\|\rho-a_j\rho a_j\|_1
\leq2\|(1-a_j)\rho^{\frac{1}{2}}\|_2\leq2\sqrt{c_j},
\]
so $\rho_j\to\rho$ in $L^1$.
Since $a_j\in\cN\bar\otimes\cQ$, the trace-preserving completely
positive map
\[
\omega\longmapsto a_j\omega a_j+\tau\bigl((1-a_j^2)\omega\bigr)1
\]
commutes with $\bE_{\cN}\otimes\mathrm{id}_{\cQ}$. Data processing
therefore gives
\[
H\bigl(\rho_j\Vert(\bE_{\cN}\otimes\mathrm{id}_{\cQ})(\rho_j)\bigr)
\leq H(\rho\Vert\sigma).
\]
Both $\Phi_t^*\otimes\mathrm{id}_{\cQ}$ and
$\bE_{\cN}\otimes\mathrm{id}_{\cQ}$ are contractions on $L^1$.
Applying \eqref{eq: CMLSI for bounded operator} to $\rho_j$ and using
joint lower semicontinuity of relative entropy in $L^1$
\cite[Theorem~3.7(1)]{Araki1977} gives the same decay estimate for $\rho$.
Since the rate is independent of $\cQ$, it follows that
\[
\alpha_{\CMLSI}\geq\frac{\lambda_{\GNS}}{\eta(\delta^2)}.
\]

Differentiating $\kappa(C)=\eta(C)e^{1-\eta(C)}$ and using the integral formula
for $\kappa(C)$ gives
\[
C(\eta(C)-1)\left(\eta'(C)-\frac{1}{C}\right)
=1-e^{\eta(C)-\log C-1}
\int_0^1\left(\frac{Cu}{1+(C-1)u}\right)^2\,du.
\]
At $C=2$, we have $\eta(2)>3$, since $\kappa(2)=2\log 2-1<3e^{-2}$.
The integral is at least $\int_0^1 u^2\,du=\frac{1}{3}$, so the right-hand
side is less than $1-\frac{e^2}{6}<0$. If it had a first zero for $C>2$,
then $\eta'(C)=\frac{1}{C}$ there. At that point the exponential factor has
zero derivative and the integral has strictly positive derivative,
so the right-hand side has negative derivative, contradicting its
approach to zero from below. Hence $\eta'(C)<\frac{1}{C}$ for all $C\geq2$,
and $\eta(C)-\log C$ is strictly decreasing on $[2,\infty)$.

Hence $\eta(C)-\log C\leq \eta(2)-\log 2<2.382$ for $C\geq2$.
Taking $C=\delta^2\geq2$ gives
\[
\alpha_{\CMLSI}\geq\frac{\lambda_{\GNS}}{\eta(\delta^2)}
\geq\frac{\lambda_{\GNS}}{2\log\delta+2.382}.
\]
This completes the proof.
\end{proof}

\begin{remark}
In the proof of Theorem~\ref{thm:irreducible-cmlsi},
irreducibility is used only to establish trace preservation
and the strict positivity of $\lambda_{\GNS}$.
Corollary~\ref{cor:reducible-cmlsi} gives the corresponding estimates
for reducible finite-index inclusions of finite factors.

The complete Pimsner--Popa index of $\bE_{\cN}$ is
$\delta^2$. In the normalization of
\eqref{eq: cMLSI}, Gao and Rouz\'e obtained the lower bound
$\frac{\lambda_{\GNS}}{2\delta^2}$ under trace symmetry
\cite[Theorem~1.1 and Remark~3.4]{GR2022}. In finite dimensions,
Gao and Guo obtained $\frac{(1-\log 2)\lambda_{\GNS}}{4(1+2\log\delta)}$ for matrix
amplifications under a faithful asymptotic conditional expectation
and a positive GNS spectral gap, without assuming symmetry
\cite[Corollary~1.2]{GG2026Tight}.

The return-time argument of Gao, Junge, LaRacuente, and Li
\cite[Lemma~2.3 and Theorem~2.5]{GJLL2025} also applies here.
Fix $0<\varepsilon<1$, set $s=\frac{t}{n}$, and take
$m=\left\lceil\frac{2\log\delta-\log\varepsilon}{2\lambda_{\GNS}s}\right\rceil$.
By \eqref{eq:symmetrized-channel-powers},
$S=(\Phi_s\Phi_s^*)^m-\bE_{\cN}$ has $L^2$ operator norm at most
$\frac{\varepsilon}{\delta^2}$. Testing this estimate on $xb$ for $b\in\cN$
gives $\bE_{\cN}(|S(x)|^2)\leq\frac{\varepsilon^2}{\delta^4}\bE_{\cN}(|x|^2)$.
If $x\geq0$ and $\bE_{\cN}(x)=1$, the Pimsner--Popa inequality gives
$x\leq\delta^2 1$ and $|S(x)|^2\leq\delta^2\bE_{\cN}(|S(x)|^2)\leq\varepsilon^2 1$.
For invertible $x>0$, apply this estimate to
$\bE_{\cN}(x)^{-\frac{1}{2}}x\bE_{\cN}(x)^{-\frac{1}{2}}$.
Passing to the limit for general $x\geq0$ and repeating the argument
at each matrix level gives
\[
(1-\varepsilon)\bE_{\cN}\leq_{\mathrm{cp}}(\Phi_s\Phi_s^*)^m
\leq_{\mathrm{cp}}(1+\varepsilon)\bE_{\cN}.
\]
Combining \cite[Lemma~2.3]{GJLL2025} with \eqref{eq:relative entropy phi2}
and letting $n\to\infty$ as above yields
\[
\alpha_{\CMLSI}\geq
\frac{\lambda_{\GNS}}{2\log\delta-\log\varepsilon}
\left(\frac{1-\varepsilon}{1+\varepsilon}
-\frac{\varepsilon}{(1-\varepsilon)\kappa(2)}\right).
\]
At $\varepsilon=\frac{1}{10}$ the factor in parentheses is at least
$\frac{1}{2}$, giving $\frac{\lambda_{\GNS}}{4\log\delta+2\log 10}$.
Taking $\varepsilon=\frac{1}{2\log\delta}$ as $\delta\to\infty$ gives
the lower bound $\frac{(1-o(1))\lambda_{\GNS}}{2\log\delta}$.
The proof of Theorem~\ref{thm:irreducible-cmlsi} gives the more precise bound
$\eta(\delta^2)\leq 2\log\delta+2.382$.
Moreover, since $\kappa(\delta^2)\sim\frac{2\log\delta}{\delta^2}$,
\eqref{defn: etaC} first gives $\eta(\delta^2)\sim 2\log\delta$ and
then $\eta(\delta^2)=2\log\delta+1+o(1)$.
\end{remark}

\begin{remark}\label{rem: index 2 attain constants}
If $1<\delta^2<3$, 
then
$\cN'\cap\cM_1=\operatorname{span}\{e_{\cN},1-e_{\cN}\}$ by irreducibility and the Jones index bound.
Since $\cL$ vanishes on $L^2(\cN)$, it follows that
$\cL=\lambda_{\GNS}(\mathrm{id}_{\cM}-\bE_{\cN})$.
When $\delta^2=2$, the complete Pimsner--Popa inequality shows that $2\bE_{\cN}-\mathrm{id}_{\cM}$
is a trace-preserving quantum channel. Since its square is the
identity, it preserves relative entropy by data processing in
both directions. The same holds at every auxiliary level.

Fix such a level and suppress the amplification. For a bounded
state density $\rho\geq c1$ with $c>0$, set $\sigma=\bE_{\cN}\rho$
and $\rho_s=\sigma+s(\rho-\sigma)$ for $-1\leq s\leq1$.
Since $2\bE_{\cN}-\mathrm{id}_{\cM}$ fixes $\sigma$ and maps
$\rho_s$ to $\rho_{-s}$, the function
$F(s)=H(\rho_s\Vert\sigma)$ is even. Moreover,
\[
F''(s)=\lim_{h\to0}\frac{2}{h^2}H(\rho_{s+h}\Vert\rho_s),
\qquad -1<s<1.
\]
Joint convexity of relative entropy therefore implies that $F''$
is convex. Being even, $F''$ is nondecreasing on $[0,1)$.
Since $F(0)=F'(0)=0$, it follows that, for $0\leq s\leq1$,
\[
F(s)
=s^2\int_0^1(1-u)F''(su)\,du
\leq s^2\int_0^1(1-u)F''(u)\,du
=s^2F(1).
\]
Now $\Phi_t^*(\rho)=\sigma+e^{-\lambda_{\GNS} t}(\rho-\sigma)$, so
taking $s=e^{-\lambda_{\GNS} t}$ gives
\[
H(\Phi_t^*(\rho)\Vert\sigma)
\leq e^{-2\lambda_{\GNS} t}H(\rho\Vert\sigma).
\]
The approximation in the proof of
Theorem~\ref{thm:irreducible-cmlsi} extends this estimate to all
normal state densities.  Together with
$\alpha_{\CMLSI}\leq\alpha_{\MLSI}\leq\lambda_{\GNS}$, this yields
$\alpha_{\CMLSI}=\alpha_{\MLSI}=\lambda_{\GNS}$.
\end{remark}

The following examples show that the upper bound in
Theorem~\ref{thm:irreducible-cmlsi} is attained and that the lower
bound is sharp up to an absolute multiplicative constant as the
Jones index $\delta^2$ tends to infinity.
\begin{proposition}\label{prop:sharpness-fixed-index}
For every $\delta^2\geq24$, there is an irreducible finite-index inclusion
$\cN\subset\cM$ of type $\mathrm{II}_1$ factors with Jones index $\delta^2$
admitting two $\cN$-$\cN$ bimodule quantum Markov semigroups with nonselfadjoint
generators. Both semigroups have fixed-point algebra $\cN$ and
spectral gap $\lambda_{\GNS}=1$. For one of them,
\[
\alpha_{\CMLSI}=\alpha_{\MLSI}=1,
\]
whereas for the other,
\[
\frac{1}{2\log\delta+2.382}
\leq \frac{1}{\eta(\delta^2)}
\leq \alpha_{\CMLSI}
\leq \alpha_{\MLSI}
\leq \frac{11}{2\log\delta}.
\]
\end{proposition}

\begin{proof}
For each prime $q\geq17$, let $G_q$ and $S_q$ be the group and
symmetric generating set of the Lubotzky--Phillips--Sarnak graph
$X^{13,q}$ \cite{LPS1988}. This is a connected $14$-regular Ramanujan
Cayley graph, and its order $m_q$ is either $q(q^2-1)$ or
$\frac{q(q^2-1)}{2}$ \cite[Theorem~4.2.2]{DSV2003}.
If $q'$ is the next prime after $q$, Bertrand's postulate gives
$q'\leq2q-1$, so $m_{q'}<16m_q$.

If $m_q\leq\frac{\delta^2}{8}$ for some prime $q\geq17$, choose the
largest such $q$ and set $(G,S)=(G_q,S_q)$ and $m=m_q$. Then
$8m\leq\delta^2<8m_{q'}<128m$. The norm-$13$ quaternions $3+2i$
and $3-2i$ give distinct inverse generators $u,u^{-1}\in S$
\cite[Section~2.6 and Lemma~4.2.1]{DSV2003}.
If no such prime exists, take $G=\mathbb Z/3\mathbb Z$, $m=3$, and
$S=\{u,u^{-1}\}$ for a generator $u$. In this case
$8m\leq\delta^2<8m_{17}\leq8\cdot17(17^2-1)$.

Let $\lambda_s$ be the left regular unitary on $\ell^2(G)$ given
by $\lambda_s\delta_g=\delta_{sg}$ for $s,g\in G$. On the hyperfinite
$\mathrm{II}_1$ factor
\[
\cR=\bar\bigotimes_{n=1}^{\infty}
\bigl(\cB(\ell^2(G)),\operatorname{tr}_m\bigr),
\]
let $G$ act by $\theta_s=\bigotimes_{n=1}^{\infty}\operatorname{Ad}(\lambda_s),
\;
\operatorname{Ad}(\lambda_s)(x)=\lambda_s x\lambda_s^*$.
This outer action gives an irreducible finite-index inclusion
$\cR^G\subset\cR$ of type $\mathrm{II}_1$ factors with Jones index
$m$ \cite[Example~2.3.3]{Jones1983}.
On the diagonal algebra of the first tensor factor,
$\theta_s(E_{g,g})=E_{sg,sg}$ for all $s,g\in G$, so the induced
action is left translation on $G$.

Let $\lambda_G$ be the spectral gap of the
uniform walk on $G$, given by
\[
\lambda_G
=
\inf_{\substack{\|f\|_2=1\,,f\perp\mathbf 1}}\left< f, (\id-\frac{1}{|S|}\sum_{s \in S}\lambda_s ) f \right>=
\inf_{\substack{\|f\|_2=1\,,f\perp\mathbf 1}}
\frac{1}{2|S|}
\sum_{s\in S}\|\lambda_s f-f\|_2^2.
\]
For $G_q$, the Ramanujan bound gives
$\lambda_G\geq1-\frac{2\sqrt{13}}{14}=1-\frac{\sqrt{13}}{7}$.
For $\mathbb Z/3\mathbb Z$, the transition operator acts as
$-\frac{1}{2}$ on $\mathbf 1^\perp$, so $\lambda_G=\frac{3}{2}$.

Choose $0<\varepsilon<\frac{1}{|S|}$ and define a probability measure
$\mu$ on $S$ by
\[
\mu(u)=\frac{1}{|S|}+\varepsilon,\qquad
\mu(u^{-1})=\frac{1}{|S|}-\varepsilon,\qquad
\mu(s)=\frac{1}{|S|}
\quad\text{for }s\in S\setminus\{u,u^{-1}\}.
\]
Each $\theta_s$ is a trace-preserving $*$-automorphism fixing
$\cR^G$ pointwise. Their convex combination $\sum_{s\in S}\mu(s)\theta_s$
is therefore a normal trace-preserving $\cR^G$-$\cR^G$ bimodule quantum
channel. Define the normalized generator on $\cR$ by
$\cL_G=\frac{1}{\lambda_G}
\left(\mathrm{id}-\sum_{s\in S}\mu(s)\theta_s\right)$.
Then 
\[
\begin{aligned}
\frac{\cL_G+\cL_G^*}{2}
=\frac{1}{\lambda_G}
\left(\mathrm{id}-\frac{1}{|S|}\sum_{s\in S}\theta_s\right),\quad
\cL_G-\cL_G^*
=-\frac{2\varepsilon}{\lambda_G}
\bigl(\theta_u-\theta_{u^{-1}}\bigr).
\end{aligned}
\]
Since $\theta_u$ and $\theta_{u^{-1}}$ send $E_{e,e}$ to distinct
diagonal matrix units, $\cL_G$ is nonselfadjoint. Recall
that the first diagonal algebra carries the regular representation
of $G$, which contains every irreducible representation of $G$.
Thus 
$\frac{\cL_G+\cL_G^*}{2}$ has the spectral gap $\lambda_{\GNS}=1$ on $L^2(\cR) \ominus L^2(\cR^G)$.

Finally, the expansion
\begin{equation}\label{eq: G semigroup}
e^{-t\cL_G}
=
e^{-\frac{t}{\lambda_G}}
\sum_{k=0}^{\infty}
\frac{\left(\frac{t}{\lambda_G}\right)^k}{k!}
\left(\sum_{s\in S}\mu(s)\theta_s\right)^k
\end{equation}
shows that the number of jumps by time $t$ is Poisson with mean
$\frac{t}{\lambda_G}$. In particular, the jump rate $\frac{1}{\lambda_G}$ is
bounded independently of $G$.

Take the tensor product of three irreducible inclusions of type
$\mathrm{II}_1$ factors with Jones indices
$2$, $m$, and $\frac{\delta^2}{2m}$, using $\cR^G\subset \cR$ for the
second inclusion. 
Since $\frac{\delta^2}{2m}\geq4$, the third inclusion exists by
\cite[Theorem~3.6]{SU2002}. This gives an irreducible finite-index
inclusion $\cN\subset\cM$ of type $\mathrm{II}_1$ factors with Jones
index $\delta^2$. Let $\bE_1,\bE_2,\bE_3$ be the
trace-preserving conditional expectations acting on the respective
coordinates, so that $\bE_{\cN}=\bE_1\bE_2\bE_3$. Consider the generators
\[
\begin{aligned}
\cL_1&=(\mathrm{id}-\bE_1)+2(\mathrm{id}-\bE_2\bE_3)+\cL_G,\\
\cL_2&=(\mathrm{id}-\bE_1)+\cL_G+(\mathrm{id}-\bE_3),
\end{aligned}
\]
where $\cL_G$ acts on the second coordinate. Both are nonselfadjoint
$\cN$-$\cN$ bimodule quantum Markov generators. The self-adjoint
part of each vanishes on $L^2(\cN)$ and is bounded below by the
identity on its orthogonal complement, with equality on vectors
supported on the first coordinate and orthogonal to its fixed
algebra. Thus both semigroups have fixed-point algebra $\cN$ and
spectral gap one.

For $\cL_1$, fix an arbitrary finite tracial auxiliary algebra and
suppress the amplification. The three terms in $\cL_1^*$ commute,  the chain rule gives
\[
\begin{aligned}
H(e^{-t\cL_1^*}\rho\Vert \bE_{\cN}\rho)
&=
H(e^{-t\cL_1^*}\rho\Vert e^{-t\cL_1^*}\bE_1\rho)
+
H(e^{-t\cL_1^*}\bE_1\rho\Vert \bE_{\cN}\rho).
\end{aligned}
\]
Since $e^{-t(\mathrm{id}-\bE_1)}\bE_1\rho=\bE_1\rho$, data processing and
Remark~\ref{rem: index 2 attain constants} give
\begin{equation}\label{eq: L1 estimate 1}
H(e^{-t\cL_1^*}\rho\Vert e^{-t\cL_1^*}\bE_1\rho)
\leq H(e^{-t(\mathrm{id}-\bE_1)}\rho\Vert \bE_1\rho)\leq e^{-2t}H(\rho\Vert \bE_1\rho).
\end{equation}
As $e^{-t\cL_G^*}$ fixes $\bE_{\cN}\rho$, data processing followed
by convexity of relative entropy yields
\begin{equation}\label{eq: L1 estimate 2}
H(e^{-t\cL_1^*}\bE_1\rho\Vert \bE_{\cN}\rho)
\leq
H\bigl(e^{-2t}\bE_1\rho+(1-e^{-2t})\bE_{\cN}\rho
\,\Vert\,\bE_{\cN}\rho\bigr)\leq e^{-2t}H(\bE_1\rho\Vert \bE_{\cN}\rho).
\end{equation}
Adding the two estimates \eqref{eq: L1 estimate 1} \eqref{eq: L1 estimate 2} and applying the chain rule to $\rho$, we obtain
\[
H(e^{-t\cL_1^*}\rho\Vert \bE_{\cN}\rho)
\leq e^{-2t}H(\rho\Vert \bE_{\cN}\rho).
\]
Together with Remark~\ref{remark: MLSI upper bound}, this gives
$\alpha_{\CMLSI}=\alpha_{\MLSI}=1$.

For $\cL_2$, Theorem~\ref{thm:irreducible-cmlsi} gives
$\alpha_{\CMLSI}\geq \frac{1}{\eta(\delta^2)}$.
Take $\rho=m E_{e,e}$ in the first
matrix tensor factor of $\cR$ and the identity elsewhere, where
$e$ is the identity of $G$. 
\[
\bE_{\cN}\rho
=\frac{1}{m}\sum_{g\in G}\theta_g(m E_{e,e})
=\sum_{g\in G}E_{g,g}=1,
\qquad
H(\rho\Vert 1)=\log m.
\]
Write $\alpha=\alpha_{\MLSI}$ for this semigroup. We already have
$\alpha\leq1$, so in the cyclic case
$\alpha\log(\delta^2)\leq\log\!\bigl(8\cdot17(17^2-1)\bigr)<11$.

For $G=G_q$, take $t=\frac{\lambda_G}{2}$ and let $p_g$ be the
probability that the adjoint walk started at $e$ is at $g$ at time $t$.
Then $e^{-t\cL_2^*}\rho=m\sum_{g\in G}p_g E_{g,g}$ and hence
\[
H(e^{-t\cL_2^*}\rho\Vert 1)=\log m+\sum_{g\in G}p_g\log p_g.
\]
By \eqref{eq: G semigroup}, the number $K$ of jumps by time $t$ is
Poisson with mean $\frac{1}{2}$. Given $K=k$, the walk has at most
$14^k$ possible endpoints. Comparing the law of $K$ with the geometric
distribution of masses $\frac{2}{3}3^{-k}$ gives
$H(K)\leq\log\frac{3}{2}+\mathbb E[K]\log 3$, where $H(K)$ is its
Shannon entropy. By the chain rule,
\[
-\sum_{g\in G}p_g\log p_g
\leq H(K)+\mathbb E[K]\log 14
\leq\log\frac{3}{2}+\frac{1}{2}\log 42.
\]
On the other hand, MLSI at time $t$ gives
$(1-e^{-\lambda_G\alpha})\log m\leq-\sum_{g\in G}p_g\log p_g$.
Since $0\leq\alpha\leq1$, concavity gives
$1-e^{-\lambda_G\alpha}\geq\alpha(1-e^{-\lambda_G})$.
Using $\delta^2<128m$ and the lower bound on $\lambda_G$, we obtain
\[
\alpha\log(\delta^2)
\leq \log 128+
\frac{\log\frac{3}{2}+\frac{1}{2}\log 42}
{1-\exp\!\left(\frac{\sqrt{13}}{7}-1\right)}
<10.771<11.
\]
This completes the proof.
\end{proof}

\begin{remark}
Bobkov and Tetali observed that on bounded-degree expander graphs with
$n$ vertices, the spectral gap is bounded away from zero and the MLSI
constant is of order $\frac{1}{\log n}$ \cite[Remark~5.6]{BT2006}.
For each prescribed Jones index $\delta^2\geq24$,
Proposition~\ref{prop:sharpness-fixed-index} gives two semigroups on the
same irreducible inclusion, both with spectral gap $1$. One has CMLSI
constant $1$, and the other has CMLSI constant of order $\frac{1}{2\log\delta}$
as $\delta\to\infty$. Proposition~\ref{prop:reducible-cmlsi-examples}
gives a reducible example at each of the same indices.
\end{remark}

\section{CMLSI for Reducible Finite-Index Inclusions of Finite Factors}
Throughout this section, we consider a reducible finite-index inclusion
\(\cN\subset\cM\) of finite factors. For a trace-preserving
\(\cN\)-\(\cN\) bimodule quantum Markov semigroup on \(\cM\),
we show that the optimal CMLSI constant \(\alpha_{\CMLSI}\) is strictly
positive if and only if the GNS spectral gap \(\lambda_{\GNS}\) is strictly
positive. We give examples showing that the dependence of
the CMLSI lower bound on the Jones index is sharp up to an absolute
factor, and determine exactly which Jones indices admit such a semigroup
with \(\alpha_{\CMLSI}=0\).

\begin{corollary}\label{cor:reducible-cmlsi}
Consider a reducible finite-index inclusion $\cN \subset \cM$ of finite factors.
Suppose that $(\Phi_t)_{t\geq0}$ preserves $\tau$. Then
\begin{equation}\label{eq: criteria for reducible subfactors}
\alpha_{\CMLSI}>0
\quad\Longleftrightarrow\quad
\alpha_{\MLSI}>0
\quad\Longleftrightarrow\quad
\lambda_{\GNS}>0
\quad\Longleftrightarrow\quad
\ker\!\left(\frac{\cL+\cL^*}{2}\right)=L^2(\cN).
\end{equation}
Moreover, the bounds in \eqref{eq:CMLSI bounds} hold.
\end{corollary}

\begin{proof}
Since $(\Phi_t)_{t\geq0}$ preserves $\tau$, it acts by contractions
on $L^2(\cM)$, so $\frac{\cL+\cL^*}{2}$ is positive.
Both $\Phi_t$ and $\Phi_t^*$ fix $L^2(\cN)$ pointwise by the argument
of Lemma~\ref{lem:bistochastic-bimodule}. Thus $\frac{\cL+\cL^*}{2}$
vanishes on $L^2(\cN)$. By bimodularity, this operator belongs
to $\cN'\cap\cM_1$, which is finite-dimensional because the
inclusion has finite index. Hence it has finite spectrum, and
$\lambda_{\GNS}>0$ if and only if its kernel is exactly $L^2(\cN)$.

Lemma \ref{lem:entropy-linearization} gives $\alpha_{\CMLSI}\leq\alpha_{\MLSI}\leq\lambda_{\GNS}$.
If $\lambda_{\GNS}=0$, data processing gives the entropy decay estimate
with rate zero at every auxiliary level, so both optimal constants
are zero.

Suppose that $\lambda_{\GNS}>0$. Since $\Phi_t^*$ fixes $L^2(\cN)$
pointwise and leaves its orthogonal complement invariant, the
definition of $\lambda_{\GNS}$ gives
\[
\|\Phi_t^*-e_{\cN}\|_{2\to2}\leq e^{-\lambda_{\GNS} t}.
\]
This estimate is preserved under tensoring with the identity on
$L^2(\cQ)$. For type $\mathrm{II}_1$ factors, the entropy argument in the proof of
Theorem~\ref{thm:irreducible-cmlsi} therefore applies and yields
\[
\alpha_{\CMLSI}\geq\frac{\lambda_{\GNS}}{\eta(\delta^2)}
\geq\frac{\lambda_{\GNS}}{2\log\delta+2.382}.
\]

For matrix factors, write $\cM=\cN\otimes M_k(\mathbb C)$ and tensor the
inclusion with the hyperfinite $\mathrm{II}_1$ factor $\cR$. Then
$L^2(\cR\bar\otimes\cM)$ is the direct sum of $k^2$ copies of
$L^2(\cR\bar\otimes\cN)$ as a left $\cR\bar\otimes\cN$-module, so the
Jones index is again $k^2$. Taking slices on $\cR$ gives
$\cR\bar\otimes\cN$ as the fixed-point algebra of
$(\mathrm{id}_{\cR}\otimes\Phi_t)_{t\geq0}$. On
$L^2(\cR)\otimes(L^2(\cM)\ominus L^2(\cN))$, the self-adjoint part
of the generator is $\mathrm{id}\otimes\frac{\cL+\cL^*}{2}$, so its spectral
gap is $\lambda_{\GNS}$. For any auxiliary algebra $\cQ$ and any state density
$\rho$ on $\cM\bar\otimes\cQ$, apply the type $\mathrm{II}_1$ estimate
to $1_{\cR}\otimes\rho$. The normalized trace on $\cR$ then gives
exactly \eqref{eq: cMLSI} for $\rho$ with the same rate.
\end{proof}

\begin{proposition}\label{prop:reducible-cmlsi-examples}
For every $\delta^2\geq24$, there is a reducible finite-index inclusion
$\cN\subset\cM$ of type $\mathrm{II}_1$ factors with Jones index $\delta^2$
admitting two trace-preserving
$\cN$-$\cN$ bimodule quantum Markov semigroups with nonselfadjoint
generators. Both semigroups have fixed-point algebra $\cN$ and
spectral gap $\lambda_{\GNS}=1$. For the first semigroup,
\[
\alpha_{\CMLSI}=\alpha_{\MLSI}=1,
\]
whereas for the second,
\[
\frac{1}{2\log\delta+2.382}
\leq \frac{1}{\eta(\delta^2)}
\leq \alpha_{\CMLSI}
\leq \alpha_{\MLSI}
\leq \frac{11}{2\log\delta}.
\]
\end{proposition}

\begin{proof}
Let $m$ be the order of the group chosen in the proof of
Proposition~\ref{prop:sharpness-fixed-index}. Since $\frac{\delta^2}{2m}\geq4$,
we may take the third inclusion in that construction to be reducible and of index $\frac{\delta^2}{2m}$
by \cite[p.~6, proof of Corollary~2.2.5]{Jones1983}.
The proof of Proposition~\ref{prop:sharpness-fixed-index} now applies
with Corollary~\ref{cor:reducible-cmlsi} providing the CMLSI lower bound.
In particular, the MLSI upper bound for the second semigroup uses only
the random walk and the test density on the second tensor factor,
so the same constant $11$ applies.
\end{proof}
The Jones indices of reducible finite-index inclusions of finite factors
form the interval $[4,\infty)$, already realized by inclusions of type
$\mathrm{II}_1$ factors. Every such inclusion $\cN\subset\cM$ admits a trace-preserving
$\cN$-$\cN$ bimodule quantum Markov semigroup $(\Phi_t)_{t \ge 0}$ with $\Fix(\Phi)=\cN$ and $\alpha_{\CMLSI}>0$. Indeed, take
\[
\Phi_t=e^{-t}\mathrm{id}_{\cM}+(1-e^{-t})\bE_{\cN},
\qquad t\geq 0.
\]
For any finite von Neumann algebra $\cQ$ with a faithful normal
tracial state and any normal state density $\rho$ on
$\cM\bar\otimes\cQ$, set
$\sigma=(\bE_{\cN}\otimes\mathrm{id}_{\cQ})(\rho)$.
By convexity of relative entropy in its first argument,
\[
H\bigl((\Phi_t^*\otimes\mathrm{id}_{\cQ})(\rho)\Vert\sigma\bigr)
=H\bigl(e^{-t}\rho+(1-e^{-t})\sigma\Vert\sigma\bigr)
\leq e^{-t}H(\rho\Vert\sigma).
\]
Thus $\alpha_{\CMLSI}\geq \frac{1}{2}$.

Theorem~\ref{thm:zero-cmlsi-intermediate} characterizes the
reducible finite-index inclusions $\cN\subset\cM$ of finite factors that admit a trace-preserving
$\cN$-$\cN$ bimodule quantum Markov semigroup with fixed-point
algebra $\cN$ and $\alpha_{\CMLSI}=0$.
Theorem~\ref{thm:zero-cmlsi-indices} then determines precisely
which Jones indices occur for such inclusions.

\begin{theorem}\label{thm:zero-cmlsi-intermediate}
Consider a reducible finite-index inclusion $\cN \subset \cM$ of finite factors.
There exists a trace-preserving $\cN$-$\cN$ bimodule quantum
Markov semigroup $(\Phi_t)_{t\geq0}$ on $\cM$ such that
\[
\operatorname{Fix}(\Phi)=\cN
\qquad\text{and}\qquad
\alpha_{\CMLSI}=\alpha_{\MLSI}=0
\]
if and only if there exist an intermediate von Neumann algebra
$\cN\subsetneq\mathcal B\subsetneq\cM$ and a self-adjoint element
$h\in\cN'\cap\cM$ such that
\begin{equation}\label{eq:subalgebra cap commutant}
\mathcal B\cap\{h\}'=\cN. 
\end{equation}
In this case, one may take
\begin{equation}\label{eq: generator for intermediate alg}
\cL(x)=x-\bE_{\mathcal B}(x)-i[h,x],
\qquad x\in\cM,
\end{equation}
where $\bE_{\mathcal B}$ is the trace-preserving conditional
expectation onto $\mathcal B$.
\end{theorem}

\begin{proof}
Suppose first that such $\mathcal B$ and $h$ exist, and take
$\cL$ as above. The semigroups generated, in our sign convention,
by $\mathrm{id}_{\cM}-\bE_{\mathcal B}$ and by $-i[h,\cdot]$
are both trace-preserving and $\cN$-$\cN$ bimodular.
The Lie--Trotter product formula
\cite{Trotter1959} therefore shows that $e^{-t\cL}$ is a
trace-preserving $\cN$-$\cN$ bimodule quantum Markov semigroup.
Since
\[
\frac{\cL+\cL^*}{2}=\mathrm{id}_{\cM}-\bE_{\mathcal B},
\qquad
\operatorname{Re}\langle x,\cL(x)\rangle
=\|x-\bE_{\mathcal B}(x)\|_2^2,
\]
an element $x\in\cM$ satisfies $\cL(x)=0$ if and only if
$x\in\mathcal B$ and $[h,x]=0$. Hence
$\operatorname{Fix}(\Phi)=\ker(\cL|_{\cM})=\mathcal B\cap\{h\}'=\cN$.
The symmetrized semigroup $\Phi^{\mathrm{sym}}_t=e^{-t\frac{\cL+\cL^*}{2}}$
has fixed-point algebra $\mathcal B$. Its generator therefore has kernel
$L^2(\mathcal B)\supsetneq L^2(\cN)$, so
Corollary~\ref{cor:reducible-cmlsi} gives
$\alpha_{\CMLSI}=\alpha_{\MLSI}=0$.

Conversely, suppose that such a semigroup exists, with
$\operatorname{Fix}(\Phi)=\cN$. By the product formula applied to
$\Phi_t$ and $\Phi_t^*$, the maps $\Phi^{\mathrm{sym}}_t=e^{-t\frac{\cL+\cL^*}{2}}$
form a trace-preserving quantum Markov semigroup. Its fixed-point
space $\mathcal B=\operatorname{Fix}(\Phi^{\mathrm{sym}})$ is a von
Neumann algebra by the Schwarz inequality and faithfulness of
$\tau$. The argument used in the proof of
Lemma~\ref{lem:poisson} gives
\[
L^2(\mathcal B)=\ker\!\left(\frac{\cL+\cL^*}{2}\right).
\]
Both $\Phi_t$ and $\Phi_t^*$ fix $\cN$ pointwise. Thus
$\cN\subseteq\mathcal B$, and Corollary~\ref{cor:reducible-cmlsi}
shows that this inclusion is strict.

For $x\in\mathcal B$, differentiating the Schwarz inequality
$\Phi_t(x)^*\Phi_t(x)\leq\Phi_t(x^*x)$ at $t=0$ gives
\[
\cL(x)^*x+x^*\cL(x)-\cL(x^*x)\geq0.
\]
Since $\tau\circ\cL=0$, the trace of the left-hand side is
$2\operatorname{Re}\langle x,\cL(x)\rangle=0$.
Faithfulness of $\tau$ therefore gives equality. Polarizing in $x$
and using that $\cL$ preserves adjoints gives
\[
\cL(x^*y)=\cL(x^*)y+x^*\cL(y),\qquad x,y\in\mathcal B.
\]
Replacing $x$ by $x^*$ gives the Leibniz rule, so $\cL|_{\mathcal B}$
is a bounded $*$-derivation from the von Neumann subalgebra $\mathcal B$
into the finite von Neumann algebra $\cM$. By
\cite[Corollary~8.2]{BHLS2022}, there is an $a\in\cM$ such that
$\cL(x)=[a,x]$ on $\mathcal B$. Since $\cL$ preserves adjoints,
$a+a^*$ commutes with $\mathcal B$. Thus $h=\frac{i(a-a^*)}{2}$ is self-adjoint and
\[
\cL(x)=-i[h,x],\qquad x\in\mathcal B.
\]
As $\cL$ vanishes on $\cN$, we have $h\in\cN'\cap\cM$.
Finally,
\[
\mathcal B\cap\{h\}'
=\{x\in\mathcal B:\cL(x)=0\}
=\operatorname{Fix}(\Phi)
=\cN.
\]
If $h\in\mathcal B$, then $h\in\mathcal B\cap\{h\}'=\cN$, so
$h\in\cN'\cap\cN=\mathbb C1$. This would give $\mathcal B=\cN$.
Thus $h\notin\mathcal B$ and $\mathcal B\subsetneq\cM$.
\end{proof}

\begin{remark}\label{rem:exponential-convergence}
For any finite-index inclusion $\cN \subset \cM$ of finite factors, every
trace-preserving $\cN$-$\cN$ bimodule quantum Markov semigroup on $\cM$ with fixed-point
algebra $\cN$ satisfies
\[
\|\Phi_t-\bE_{\cN}\|_{2\to2}\leq K e^{-ct},\qquad t\geq0,
\]
for some $K\geq1$ and $c>0$ depending on the semigroup. In particular,
this convergence holds for the semigroups with $\alpha_{\CMLSI}=0$ in
Theorem~\ref{thm:zero-cmlsi-indices}.

When $\lambda_{\GNS}>0$, the estimate holds with $K=1$ and $c=\lambda_{\GNS}$ by
\eqref{eq:contraction} and the proof of Corollary~\ref{cor:reducible-cmlsi}.
Suppose $\lambda_{\GNS}=0$. By bimodularity, $\cL$ belongs to the
finite-dimensional algebra $\cN'\cap\cM_1$. Its restriction to
$L^2(\cM)\ominus L^2(\cN)$ therefore has finite spectrum, and
$L^2$-contractivity excludes nontrivial Jordan blocks on the imaginary
axis. If this restriction had a purely imaginary eigenvalue, its spectral
projection, being a polynomial in the restriction, would preserve the dense
subspace $(\ker\bE_{\cN})\Omega$. Thus there would be a nonzero
$x\in\ker\bE_{\cN}\subset\cM$ with $\cL(x)=-i\omega x$. Since
$\operatorname{Fix}(\Phi)=\cN$, we have $\omega\neq0$, and replacing $x$
by $x^*$ if necessary gives $\omega>0$.

Now $\Phi_t(x)=e^{i\omega t}x$. The Schwarz inequality gives
$\Phi_t(x^*x)\geq x^*x$, and trace preservation gives equality. Hence
$x^*x\in\cN$. Also $\operatorname{Re}\langle x,\cL(x)\rangle=0$, so
$x$ belongs to the fixed-point algebra $\mathcal B$ of the symmetrized
semigroup. By the proof of Theorem~\ref{thm:zero-cmlsi-intermediate},
$[h,x]=\omega x$ for some self-adjoint $h\in\cN'\cap\cM$. Let $p$ be the
spectral projection for the largest eigenvalue of $h$, which exists since
$\cN'\cap\cM$ is finite-dimensional. The commutator identity gives $xp=0$.
As $\bE_{\cN}(p)=\tau(p)1$ by factoriality of $\cN$, we obtain
\[
0=\bE_{\cN}(x^*xp)=x^*x\,\bE_{\cN}(p)=\tau(p)x^*x,
\]
a contradiction. The spectrum of the restriction thus lies in the open
right half-plane, so $e^{-t\cL}$ decays exponentially on this subspace.
\end{remark}

\begin{remark}
Li and Lu \cite[Lemma~2.3]{LiLu2024} consider a finite-dimensional Lindblad
semigroup whose dissipative part is KMS-symmetric with respect to a faithful
state and whose Hamiltonian commutes with its density. They identify the
fixed-point algebra as the intersection of the fixed-point algebra of the
dissipative part with the commutant of the Hamiltonian.
For the generator in \eqref{eq: generator for intermediate alg},
this intersection is $\mathcal B\cap\{h\}'=\cN$.
The converse in Theorem~\ref{thm:zero-cmlsi-intermediate} recovers
such a pair from any trace-preserving bimodule semigroup with fixed-point
algebra $\cN$ and $\alpha_{\CMLSI}=0$. Its symmetrized semigroup has a
strictly larger fixed-point algebra $\mathcal B$, on which the original
generator acts as $-i[h,\cdot]$ for some self-adjoint $h\in\cN'\cap\cM$.
\end{remark}

\begin{theorem}\label{thm:zero-cmlsi-indices}
There exist a reducible finite-index inclusion $\cN \subset \cM$ of finite
factors with Jones index $\delta^2$ and a trace-preserving $\cN$-$\cN$
bimodule quantum Markov semigroup $(\Phi_t)_{t\geq0}$ on $\cM$ satisfying
\[
\operatorname{Fix}(\Phi)=\cN
\qquad\text{and}\qquad
\alpha_{\CMLSI}=0
\]
if and only if
\[
\delta^2\in
\left\{4,\frac{7+3\sqrt{5}}{2},8\right\}\cup[9,\infty).
\]
The same characterization holds for $\alpha_{\MLSI}=0$.
In particular, consider a reducible finite-index inclusion $\cN\subset\cM$
of finite factors with $\delta^2\in(4,9)\setminus\{\frac{7+3\sqrt{5}}{2},\,8\}$.
Then every trace-preserving $\cN$-$\cN$ bimodule quantum Markov semigroup on $\cM$
with fixed-point algebra $\cN$ satisfies $0<\alpha_{\CMLSI}\leq\alpha_{\MLSI}$.
\end{theorem}

\begin{proof}
By Corollary \ref{cor:reducible-cmlsi}, $\alpha_{\CMLSI}=0$ if and only if
$\alpha_{\MLSI}=0$. It therefore suffices to consider
$\alpha_{\CMLSI}$. For a reducible inclusion of matrix factors the index
is $k^2$ with $k\geq2$, so the only such index below $9$ is $4$.
For the rest of the necessity argument, assume that the factors are of
type $\mathrm{II}_1$, that $\alpha_{\CMLSI}=0$, and that $\delta^2<9$.
For any partition of $1$ into nonzero projections
$p_1,\ldots,p_k\in\cN'\cap\cM$, the Jones corner index formula
\cite[Section~2.2]{Jones1983}, in the form \cite[Eq.~(0.14)]{PP1986}, gives
\begin{equation}\label{eq:reducible-corner-index}
\delta^2
=\sum_{i=1}^k\frac{[p_i\cM p_i:\cN p_i]}{\tau(p_i)}
\geq\sum_{i=1}^k\frac{1}{\tau(p_i)}
\geq k^2.
\end{equation}
Here each corner index is at least one, and the last inequality follows
from Cauchy--Schwarz and $\sum_i\tau(p_i)=1$.
Since $\cN'\cap\cM$ is finite-dimensional and the inclusion is
reducible, a partition of $1$ into minimal projections of
$\cN'\cap\cM$ must have exactly two terms. Hence $\cN'\cap\cM$
is isomorphic to either $M_2(\mathbb C)$ or $\mathbb C^2$.

If $\cN'\cap\cM\cong M_2(\mathbb C)$, the two projections in such a
partition are equivalent in $\cN'\cap\cM$. They therefore have trace $\frac{1}{2}$,
and their corner inclusions have the same index $\frac{\delta^2}{4}<\frac{9}{4}$.
The Jones index theorem \cite{Jones1983} gives
$\frac{\delta^2}{4}\in\{1,2\}$, so $\delta^2\in\{4,8\}$.

Suppose now that $\cN'\cap\cM\cong\mathbb C^2$.
By Theorem~\ref{thm:zero-cmlsi-intermediate}, there exist
an intermediate von Neumann algebra
$\cN\subsetneq\mathcal B\subsetneq\cM$ and a self-adjoint
$h\in\cN'\cap\cM$ such that $\mathcal B\cap\{h\}'=\cN$.
Since $\cN'\cap\cM$ is abelian, every element of
$\cN'\cap\mathcal B$ commutes with $h$ and hence belongs to $\cN$.
Thus $\cN'\cap\mathcal B=\mathbb C1$, so $\mathcal B$ is a factor.
If $\mathcal B'\cap\cM$
were nonscalar, it would equal $\cN'\cap\cM$ and hence contain $h$.
This would imply $\mathcal B=\mathcal B\cap\{h\}'=\cN$,
contradicting $\cN\subsetneq\mathcal B$.
Therefore both inclusions $\cN\subset\mathcal B\subset\cM$
are proper and irreducible.
Let
\[
X={}_{\cN}L^2(\mathcal B)_{\mathcal B},
\qquad
Y={}_{\mathcal B}L^2(\cM)_{\cM}
\]
be the inclusion bimodules with their usual left and right multiplication
actions \cite[Section~4.1]{JS1997}. The endomorphisms of an inclusion
bimodule are precisely the left multiplication operators from the relative
commutant. Thus $X$ and $Y$ are irreducible. Write $d$ for statistical
dimension, normalized so that the identity bimodule has dimension one.
Since each of the two inclusions is irreducible and hence extremal,
its Jones index is the square of the statistical dimension of its
inclusion bimodule. Thus $d(X)^2=[\mathcal B:\cN]$ and $d(Y)^2=[\cM:\mathcal B]$
\cite[Definition~5.10 and Warning~5.11]{BDH2014}.
Their Connes fusion $X\otimes_{\mathcal B}Y$ identifies with
$H={}_{\cN}L^2(\cM)_{\cM}$. Its endomorphism algebra is
$\cN'\cap\cM\cong\mathbb C^2$. The two minimal projections $p_1,p_2$
give the orthogonal decomposition $H=p_1H\oplus p_2H$. Each summand is
irreducible because $p_i(\cN'\cap\cM)p_i=\mathbb C p_i$, and they are
inequivalent because $p_2(\cN'\cap\cM)p_1=0$. By additivity under
direct sums and multiplicativity under Connes fusion
\cite[Proposition~5.2]{BDH2014}, their statistical dimensions sum to
\[
d(H)=d(X)d(Y)
=\sqrt{[\mathcal B:\cN][\cM:\mathcal B]}
=\sqrt{[\cM:\cN]}=\delta<3.
\]

The two irreducible summands $p_1H$ and $p_2H$ are nonzero bimodules
between factors, so each has statistical dimension at least $1$
\cite[Proposition~5.2]{BDH2014}. Since their dimensions sum to
$\delta<3$, each has finite statistical dimension at most $\delta-1<2$.
The discreteness theorem for finite-index bimodules between factors
\cite[Remark~5.8]{BDH2014} therefore gives
$d(p_iH)=2\cos\!\left(\frac{\pi}{n_i}\right)$ for some integer $n_i\geq3$.
The first three values, for $n_i=3,4,5$, are $1$, $\sqrt{2}$, and
$\frac{1+\sqrt{5}}{2}$. A bimodule has dimension $1$ precisely when
it is invertible \cite[Proposition~5.2]{BDH2014}.
If neither summand is invertible, both must have dimension $\sqrt{2}$,
since $\sqrt{2}+\frac{1+\sqrt{5}}{2}>3$.
Hence $\delta=2\sqrt{2}$ and $\delta^2=8$.

If one summand, say $U$, is invertible, write
$\overline X={}_{\mathcal B}L^2(\mathcal B)_{\cN}$ for the conjugate
bimodule of $X$. Frobenius reciprocity for Connes fusion
\cite[Eq.~(4.2)]{BDH2014} gives
\[
\operatorname{Hom}_{\cN\text{-}\cM}(U,X\otimes_{\mathcal B}Y)
\cong
\operatorname{Hom}_{\mathcal B\text{-}\cM}(\overline X\otimes_{\cN}U,Y).
\]
The inclusion of $U$ is nonzero, so the space on the right is nonzero.
The bimodule $\overline X$ is irreducible, and fusion on the right
with the invertible bimodule $U$ preserves irreducibility. Thus
$\overline X\otimes_{\cN}U$ and $Y$ are isomorphic. Since
$d(\overline X)=d(X)$ and $d(U)=1$, we have $d(X)=d(Y)$, which gives
$[\mathcal B:\cN]=[\cM:\mathcal B]=\delta$.
The Jones index theorem \eqref{eq: Jones index} gives
$\delta\in\left\{2,\frac{3+\sqrt{5}}{2}\right\}$.
Consequently, the only possible values of $\delta^2$ below $9$
are $4$, $\frac{7+3\sqrt{5}}{2}$, and $8$.

Conversely, take a finite-index inclusion $\cN\subset\mathcal P$
of type $\mathrm{II}_1$ factors with Jones index
$2$ or $\frac{3+\sqrt{5}}{2}$. Let
$\cM=\langle\mathcal P,\tilde{e}_{\cN}\rangle$ be its basic construction.
Then $[\cM:\cN]=[\mathcal P:\cN]^2$, giving the indices
$4$ and $\frac{7+3\sqrt{5}}{2}$, respectively.
The projection $\tilde{e}_{\cN}\in\cN'\cap\cM$ satisfies
$\mathcal P\cap\{\tilde{e}_{\cN}\}'=\cN$
\cite[Propositions~3.1.4 and~3.1.7]{Jones1983}.
Theorem~\ref{thm:zero-cmlsi-intermediate} therefore applies
with $\mathcal B=\mathcal P$ and $h=\tilde{e}_{\cN}$.

For the remaining indices, we first show that
Theorem~\ref{thm:zero-cmlsi-intermediate} applies whenever
$\cN'\cap\cM$ is nonabelian. Choose a projection $p$ and a
self-adjoint $h$ in $\cN'\cap\cM$ such that $[h,p]\neq0$, and set
$\mathcal B=\cN p+\cN(1-p)$. Then $\mathcal B$ strictly contains
$\cN$. For $x=ap+c(1-p)$ with $a,c\in\cN$, we have
$[h,x]=(a-c)[h,p]$. For $z\in\cN'\cap\cM$, we have
$\bE_{\cN}(z)\in Z(\cN)=\mathbb C1$, so trace preservation gives
$\bE_{\cN}(z)=\tau(z)1$. Taking $z=[h,p]^*[h,p]$ yields
\[\|[h,x]\|_2^2=\|a-c\|_2^2\,\|[h,p]\|_2^2.\]
Thus $x$ commutes with $h$ precisely when $a=c$, proving that
$\mathcal B\cap\{h\}'=\cN$.
In particular, every reducible inclusion of matrix factors admits such a
semigroup, since its relative commutant is a matrix algebra of size $k\geq2$.

To realize index $8$, take a finite-index inclusion
$\mathcal P_0\subset\mathcal P_1$ of type $\mathrm{II}_1$ factors with
Jones index $2$ and consider the inclusion
\[
\mathcal P_0\otimes1
\subset
\mathcal P_1\bar\otimes M_2(\mathbb C).
\]
Its index is $8$, and its relative commutant contains
$1\otimes M_2(\mathbb C)$.

Finally, let $\cM$ be the hyperfinite $\mathrm{II}_1$ factor and fix
$0<t\leq \frac{1}{3}$. Choose mutually orthogonal projections
$p_1,p_2,p_3\in\cM$ such that
\[
p_1+p_2+p_3=1,
\qquad
\tau(p_1)=\tau(p_2)=t,
\qquad
\tau(p_3)=1-2t.
\]
There exists a partial
isometry $v\in\cM$ such that $v^*v=p_1$ and $vv^*=p_2$.
Choose isomorphisms
$\theta_1\colon\cM\to p_1\cM p_1$ and
$\theta_3\colon\cM\to p_3\cM p_3$, and define an isomorphism from $\cM$ onto $p_2\cM p_2$:
\[
\theta_2(x)=v\theta_1(x)v^*,
\qquad x\in\cM.
\]
Let $\cN=\theta(\cM)$, where $\theta(x)=\theta_1(x)+\theta_2(x)+\theta_3(x)$ for each $x\in\cM$.
Since $v=p_2vp_1$,
\[
v\theta(x)=v\theta_1(x)=\theta_2(x)v=\theta(x)v.
\]
Thus $v\in\cN'\cap\cM$. Since $p_1\in\cN'\cap\cM$ and $vp_1=v\neq 0=p_1v$, the relative
commutant $\cN'\cap\cM$ is nonabelian.

For each $i$, surjectivity of $\theta_i$ gives
$\cN p_i=\theta_i(\cM)=p_i\cM p_i$. Hence each corner inclusion
has index $1$, and \eqref{eq:reducible-corner-index} yields
\[
[\cM:\cN]
=\sum_{i=1}^3\frac{[p_i\cM p_i:\cN p_i]}{\tau(p_i)}
=\frac{2}{t}+\frac{1}{1-2t}.
\]
The right-hand side is continuous on $(0,\frac{1}{3}]$, equals $9$ at
$t=\frac{1}{3}$, and tends to infinity as $t\downarrow0$. Thus every index in $[9,\infty)$ is attained by an inclusion
with nonabelian relative commutant. The preceding construction
therefore gives the required semigroup at each such index.
\end{proof}

\begin{remark}
At index \(\frac{7+3\sqrt{5}}{2}\), a reducible finite-index inclusion
\(\cN\subset\cM\) of finite factors admits a trace-preserving bimodule quantum Markov semigroup
with fixed-point algebra \(\cN\) and \(\alpha_{\CMLSI}=0\) if and only if it has
a proper intermediate factor. For such a semigroup,
the proof of Theorem~\ref{thm:zero-cmlsi-indices} gives such a factor,
with both inclusions of index
\(\frac{3+\sqrt{5}}{2}\) and principal graph \(A_4\).
Conversely, let \(\mathcal P\) be a proper intermediate factor.
The two indices are at least \(2\) and their product is less than
\(8\), so each is less than \(4\) and both inclusions are irreducible.
Choose a nonscalar self-adjoint \(h\in\cN'\cap\cM\). The algebra
\(\mathcal P\cap\{h\}'\) contains \(\cN\), so its center lies in
\(\cN'\cap\mathcal P=\mathbb C1\). It is a proper subfactor of \(\mathcal P\)
since \(\mathcal P'\cap\cM=\mathbb C1\). As \([\mathcal P:\cN]<4\),
index multiplicativity rules out a proper intermediate factor between
\(\cN\) and \(\mathcal P\). Thus \(\mathcal P\cap\{h\}'=\cN\), and
Theorem~\ref{thm:zero-cmlsi-intermediate} gives the required semigroup.

Liu classified the four possible standard invariants for compositions
of two \(A_4\) subfactors \cite[Theorem~1.2]{Liu2015Composed}.
The hyperfinite example obtained above by the basic construction has
depth two \cite[Section~2.6.3]{DT2011}. The nontrivial simple bimodule
\(\rho\) in the even part of \(A_4\) satisfies
\(\rho\otimes\rho\cong\mathbf{1}\oplus\rho\)
\cite[Section~5]{Liu2015Composed}, the fusion rule for Fibonacci anyons
in the golden chain \cite{Feiguin2007}.

By \eqref{eq:reducible-corner-index}, a decomposition of \(1\) into \(k\)
nonzero orthogonal projections in \(\cN'\cap\cM\) forces
\([\cM:\cN]\geq k^2\). Thus \(4\) is the least index of a reducible
inclusion, and \(9\) is the first index at which three such projections
can occur. At \(t=\frac{1}{3}\) the three projections in the proof have equal
trace and the inclusion is a diagonal subfactor of index \(9\)
\cite{BDG2010}. Varying \(t\) gives the full interval \([9,\infty)\).
In the index-\(8\) example, tensoring an index-\(2\) inclusion with
\(\mathbb C\subset M_2(\mathbb C)\) gives two equivalent irreducible
bimodule summands of statistical dimension \(\sqrt2\).
\end{remark}

\section{Applications}
\label{sec:group-fusion-examples}   

In this section, we examine the bounds of Theorem~\ref{thm:irreducible-cmlsi}
and Corollary~\ref{cor:reducible-cmlsi} for trace-preserving bimodule
quantum Markov semigroups on three families of finite-index inclusions
of type \(\mathrm{II}_1\) factors. In each family,
the upper bound \(\alpha_{\MLSI}\leq\lambda_{\GNS}\) is strict, and
\(\frac{\alpha_{\CMLSI}}{\lambda_{\GNS}}\) stays bounded away from zero as the Jones
index tends to infinity.

We first derive an upper bound for \(\alpha_{\MLSI}\) that applies to
all three families. For $d>2$, set
\[
\Upsilon(d)
=
\frac{\left(\frac{1}{2}-\frac{1}{d}\right)\log(d-1)}
{\log\!\left(\frac{d^2}{4(d-1)}\right)}.
\]
Let $\cL$ generate a trace-preserving $\cN$-bimodule quantum Markov
semigroup with fixed-point algebra $\cN$. If $p\in\cM$ is a projection
satisfying $\bE_{\cN}(p)=q1$, where $q=\frac{1}{d}$, then
\begin{equation}\label{eq:examples-projection-test}
\alpha_{\MLSI}
\leq
\frac{\langle p,\cL(p)\rangle}{q(1-q)}\,\Upsilon(d).
\end{equation}
To see this, take
\[
\rho=\frac{p}{2q}+\frac{1-p}{2(1-q)}.
\]
Then $\bE_{\cN}(\rho)=1$. Both $\rho$ and $\log\rho$ lie in
$\operatorname{span}\{1,p\}$. Using $\cL(1)=\cL^*(1)=0$ and
$\tau(\cL^*(p)p)=\tau(p\cL(p))$ in \eqref{eq:entropy production}, we obtain
\[
2H(\rho\Vert1)=\log\frac{1}{4q(1-q)},\quad \mathcal I_{\cL}(\rho)
=
\frac{\langle p,\cL(p)\rangle}{q(1-q)}
\left(\frac{1}{2}-q\right)\log\frac{1-q}{q}.
\]
Substituting these expressions into
\eqref{eq:relative entropy and fisher information} yields
\eqref{eq:examples-projection-test}.

The function $\Upsilon$ is strictly decreasing on $(2,\infty)$, with
\begin{equation}\label{eq:upsilon-limits}
\lim_{d\downarrow2}\Upsilon(d)=1,\qquad
\Upsilon(d)\searrow\frac{1}{2}\quad(d\to\infty).
\end{equation}
Indeed, setting $u=\frac{1}{2}\log(d-1)$ gives
$\Upsilon(d)=\frac{u\tanh u}{2\log\cosh u}$. Both numerator and denominator
vanish at $u=0$, the denominator has positive derivative for $u>0$,
and the ratio of their derivatives, $\frac{1}{2}+\frac{u}{\sinh(2u)}$, decreases
strictly from $1$ to $\frac{1}{2}$. Thus the quotient decreases strictly
by the monotone form of l'H\^opital's rule, with the stated limits.

\subsection{Finite groups}
Proposition~\ref{prop:sharpness-fixed-index} gives irreducible examples
in which \(\frac{\alpha_{\CMLSI}}{\lambda_{\GNS}}\) equals \(1\) or tends to zero as
the index grows. The dihedral crossed products below give an irreducible
family for which this ratio tends to \(\frac{1}{2}\).

\begin{proposition}\label{prop:dihedral-cmlsi}
Let $m\geq3$ be an integer, and let the dihedral group
\[
G=\langle r,s\mid r^{5m}=s^2=1,\ srs=r^{-1}\rangle
\]
act outerly on a type $\mathrm{II}_1$ factor $R$. Set
\[
\cN=R\rtimes\langle s\rangle,\qquad
\cM=R\rtimes G,
\]
and denote the canonical unitaries by $u_g$, $g\in G$.
For $t\geq0$, $x\in R$, $j\in\mathbb Z/(5m)\mathbb Z$, and
$k\in\{0,1\}$, define
\[
\Phi_t(xu_{r^js^k})
=
\exp\!\left[
-t\left(\mathbf{1}_{\{j\ne0\}}+1-\cos\frac{2\pi j}{5}\right)
\right]xu_{r^js^k}.
\]
These crossed products give an irreducible finite-index inclusion $\cN\subset\cM$ of
type $\mathrm{II}_1$ factors with Jones index $5m$, and
$(\Phi_t)_{t\geq0}$ is a trace-preserving $\cN$-$\cN$ bimodule
quantum Markov semigroup with $\operatorname{Fix}(\Phi)=\cN$
and $\lambda_{\GNS}=1$. Moreover,
\[
\frac{1}{2}
\leq\frac{\alpha_{\CMLSI}}{\lambda_{\GNS}}
\leq\frac{\alpha_{\MLSI}}{\lambda_{\GNS}}
\leq\Upsilon(m)<1.
\]
In particular, both ratios converge to $\frac{1}{2}$ as $m\to\infty$.
\end{proposition}

\begin{proof}
Since the action of $G$ on $R$ is outer, the inclusion is
irreducible and
$[\cM:\cN]=[G:\langle s\rangle]=5m$
\cite{Gupta2008}. Let $\pi_m$ be the two-dimensional unitary
representation in which $r$ acts by rotation through $\frac{2\pi}{5}$
and $s$ by reflection about the first coordinate axis. For $\xi=(1,0)^\T$, we have
$\langle\xi,\pi_m(r^js^k)\xi\rangle=\cos\!\left(\frac{2\pi j}{5}\right)$. Hence
\[
\Psi(xu_{r^js^k})
=
\cos\!\left(\frac{2\pi j}{5}\right)\,xu_{r^js^k}
\]
defines a normal unital completely positive map on $\cM$.
Indeed, applying the vector state at $\xi$ to the second tensor
factor of the representation $xu_g\mapsto xu_g\otimes\pi_m(g)$ gives $\Psi$.
The coefficient is real, equals one on $\langle s\rangle$, and is
constant on each $\langle s\rangle$-double coset.
It follows that $\Psi$ is self-adjoint on $L^2(\cM)$, preserves the
trace, and is $\cN$-$\cN$ bimodular.

The generator is
$\cL=(\mathrm{id}-\bE_{\cN})+(\mathrm{id}-\Psi)$.
Since $\Psi$ fixes $\cN$ pointwise and is self-adjoint on $L^2(\cM)$,
we have $\Psi\bE_{\cN}=\bE_{\cN}\Psi=\bE_{\cN}$.
Thus the two summands commute. The expansion
$e^{-t(\mathrm{id}-\Psi)}=e^{-t}\sum_{n=0}^{\infty}\frac{t^n}{n!}\Psi^n$
expresses each map as a convex combination of trace-preserving
bimodule quantum channels. It follows that
\begin{equation}
\Phi_t
= e^{-t(\mathrm{id}-\Psi)}
\circ \bigl(e^{-t}\mathrm{id}+(1-e^{-t})\bE_{\cN}\bigr).
\end{equation}
The generator vanishes precisely on
$L^2(\cN)$. Its eigenvalues on the orthogonal complement are at
least one, and $\cL(u_{r^5})=u_{r^5}$. Thus
$\operatorname{Fix}(\Phi)=\cN$ and $\lambda_{\GNS}=1$.

For the CMLSI lower bound, fix a finite tracial auxiliary algebra
and suppress the amplification. For a state density $\rho$, set
$\sigma=\bE_{\cN}\rho$. Since $e^{-t(\mathrm{id}-\Psi)}$ fixes
$\sigma$, data processing and convexity give
\begin{equation}\label{eq: example1 CMLSI bounded below}
H(\Phi_t(\rho)\Vert\sigma)
\leq
H\bigl(e^{-t}\rho+(1-e^{-t})\sigma\Vert\sigma\bigr)
\leq e^{-t}H(\rho\Vert\sigma).
\end{equation}
Hence $\alpha_{\CMLSI}\geq\frac{1}{2}$.

For the MLSI upper bound, averaging over the subgroup
$\langle r^5\rangle$ of order $m$ gives the projection
$p=\frac{1}{m}\sum_{j=0}^{m-1}u_{r^{5j}}$.
Since $\langle r^5\rangle\cap\langle s\rangle=\{1\}$,
we have $\bE_{\cN}(p)=m^{-1}1$. For $1\leq a<m$, the unitary
$u_{r^{5a}}$ is an eigenvector of $\cL$ with eigenvalue one. Hence
\[
\cL(p)=p-m^{-1}1,\qquad
\langle p,\cL(p)\rangle=m^{-1}(1-m^{-1}).
\]
Equation~\eqref{eq:examples-projection-test} gives
$\alpha_{\MLSI}\leq\Upsilon(m)$. Both ratios therefore tend to $\frac{1}{2}$
by \eqref{eq:upsilon-limits}.
\end{proof}

\subsection{Fusion categories}
For the second irreducible family, we use the regular representation of
the fusion algebra of $\mathrm{SU}(2)_k$ to construct a semigroup on the
associated Longo--Rehren inclusion. Here the number of distinct positive
eigenvalues of the generator tends to infinity with \(k\), while
\(\frac{\alpha_{\CMLSI}}{\lambda_{\GNS}}\) stays bounded away from both \(0\) and \(1\).

\begin{proposition}\label{prop:su2-fusion-cmlsi}
Let $k\geq4$ and consider the irreducible finite-index inclusion
$\cN\subset\cM$ of type $\mathrm{II}_1$ factors obtained from
$\mathrm{SU}(2)_k$ by the Longo--Rehren construction.
For $0\leq j\leq k$, let $N_j$ and $d_j$ denote the fusion matrix
and the quantum dimension of the simple object $j$, respectively.
On the summand indexed by $j$ in the $\cN$-$\cN$ bimodule decomposition
of $L^2(\cM)$, let $\Psi$ act by the scalar
\[
\mu_j=\frac{\operatorname{Tr}(N_j)}{(k+1)d_j},
\]
where $\operatorname{Tr}$ is the unnormalized matrix trace.
Then $\cL=\mathrm{id}-\Psi^2$ generates a trace-preserving
$\cN$-$\cN$ bimodule quantum Markov semigroup with
$\operatorname{Fix}(\Phi)=\cN$. Its spectral gap is
$\lambda_{\GNS}=1-\mu_2^2$, and
\[
\frac{3}{8}
\leq\frac{\alpha_{\CMLSI}}{\lambda_{\GNS}}
\leq\frac{\alpha_{\MLSI}}{\lambda_{\GNS}}
<0.927.
\]
\end{proposition}

\begin{proof}
Write $\theta=\frac{\pi}{k+2}$. The Longo--Rehren inclusion is
irreducible, and its $L^2$-space is the direct sum of bimodules
indexed by the simple objects. The summand indexed by $0$ is
$L^2(\cN)$ \cite[Section~5.2]{NY2016}. From the fusion rules of
$\mathrm{SU}(2)_k$ \cite[Example~3.6]{Bischoff2016}, we obtain
\[
d_j=\frac{\sin((j+1)\theta)}{\sin\theta},
\qquad
\delta^2=\sum_{j=0}^k d_j^2
=\frac{k+2}{2\sin^2\theta}.
\]

The regular representation of the fusion algebra is admissible
\cite[Section~4]{PV2015}, so its normalized trace defines the
positive definite function $j\mapsto\mu_j$ with $\mu_0=1$.
By \cite[Theorem~5.10]{NY2016}, the associated multiplier $\Psi$ is
a normal unital completely positive $\cN$-$\cN$ bimodule map on
$\cM$. Since the scalars $\mu_j$ are real, $\Psi$ is self-adjoint on
$L^2(\cM)$. It preserves the trace because $\Psi(1)=1$. Thus the maps
\[
\Phi_t=e^{-t}\sum_{a=0}^{\infty}\frac{t^a}{a!}\Psi^{2a}
\]
form a trace-preserving bimodule quantum Markov semigroup.

The diagonal entry $(N_j)_{aa}$ is the multiplicity of $a$ in
$j\otimes a$. By the fusion rules, this multiplicity is one
precisely when $j$ is even and $\frac{j}{2}\leq a\leq k-\frac{j}{2}$, and is
zero otherwise. Thus
\[
\mu_j=
\begin{cases}
0, & j\ \text{odd},\\[1mm]
\frac{k+1-j}{(k+1)d_j}, & j\ \text{even}.
\end{cases}
\]
For even $j$, write $u=(k+1-j)\theta$. Then
$\mu_j=\frac{\sin\theta}{(k+1)\theta}\frac{u}{\sin u}$.
Since $\frac{u}{\sin u}$ increases on $(0,\pi)$, the even coefficients
$\mu_j$ decrease strictly with $j$.
Thus the number of distinct positive eigenvalues of $\cL$ tends to
infinity with $k$. It also follows that
$\operatorname{Fix}(\Phi)=\cN$ and
\[
\lambda_{\GNS}=1-\mu_2^2,\qquad
\mu_2=\frac{k-1}{(k+1)(3-4\sin^2\theta)}\leq\frac{1}{3}.
\]
Indeed,
\[
4(k+1)\sin^2\theta
\leq\frac{4\pi^2(k+1)}{(k+2)^2}
\leq\frac{5\pi^2}{9}<6
\]
for $k\geq4$. In particular, $\frac{8}{9}\leq\lambda_{\GNS}\leq1$.

For the CMLSI lower bound, we compare the states on the fusion
algebra corresponding to $\Psi$ and $\bE_{\cN}$. In the common
eigenbasis of the fusion matrices, the normalized trace gives each
character weight $\frac{1}{k+1}$. Since $(N_j)_{00}$ vanishes for $j>0$,
the multiplier associated with the vector state at the tensor unit
is $\bE_{\cN}$ \cite[Example~5.11]{NY2016}. The weight of this state
on the character indexed by $a$ is
\[
\frac{d_a^2}{\delta^2}
=\frac{2}{k+2}\sin^2((a+1)\theta)
\leq\frac{2}{k+2}.
\]
Indeed, $N_1$ is the adjacency matrix of the path on
$\{0,\ldots,k\}$, and its normalized eigenvectors have entries
$\sqrt{\frac{2}{k+2}}\sin((j+1)(a+1)\theta)$.
Thus, for $c=\frac{k+2}{2(k+1)}$, the normalized trace dominates
$c$ times the vector state at the tensor unit. Dividing this positive
difference by $1-c$ gives a state. By the multiplier correspondence
\cite[Theorem~5.10]{NY2016}, its normalized positive definite function
defines a normal unital completely positive $\cN$-$\cN$ bimodule map
$\widetilde{\Psi}$ satisfying
\[
\Psi=c\bE_{\cN}+(1-c)\widetilde{\Psi}.
\]
Since $\Psi$ and $\bE_{\cN}$ are self-adjoint on $L^2(\cM)$, so is
$\widetilde{\Psi}$. Unitality and bimodularity imply that
$\widetilde{\Psi}$ fixes $\cN$ pointwise. Thus
$\widetilde{\Psi}\bE_{\cN}=\bE_{\cN}$, and taking adjoints gives
$\bE_{\cN}\widetilde{\Psi}=\bE_{\cN}$. In particular,
$\widetilde{\Psi}$ preserves the trace. Squaring the decomposition
of $\Psi$ now gives
\[
\cL
=
\bigl(1-(1-c)^2\bigr)(\mathrm{id}-\bE_{\cN})
+(1-c)^2(\mathrm{id}-\widetilde{\Psi}^{\,2}).
\]
The two summands commute. As in the proof of
Proposition~\ref{prop:dihedral-cmlsi}, data processing and convexity
of relative entropy at every auxiliary level give
\[
\alpha_{\CMLSI}
\geq\frac{1-(1-c)^2}{2}
\geq\frac{3}{8}.
\]
Since $\lambda_{\GNS}\leq1$, it follows that
$\frac{\alpha_{\CMLSI}}{\lambda_{\GNS}}\geq\frac{3}{8}$.

For the MLSI upper bound, choose a projection $p\in\cM$ satisfying
$\bE_{\cN}(p)=\delta^{-2}1$, as in the discussion following
Theorem~3.1 in \cite{GJL2020IJM}. On $L^2(\cM)$ we have
$0\leq\cL\leq\mathrm{id}-e_{\cN}$, since the eigenvalues of $\cL$
on $L^2(\cM)\ominus L^2(\cN)$ are $1-\mu_j^2$. Hence
\[
\langle p,\cL(p)\rangle
\leq\langle p,(\mathrm{id}-e_{\cN})p\rangle
=\delta^{-2}(1-\delta^{-2}).
\]
Equation~\eqref{eq:examples-projection-test} now gives
$\alpha_{\MLSI}\leq\Upsilon(\delta^2)$. For $k\geq5$, the inequality
$\sin\theta\leq\theta$ gives
$\delta^2\geq\frac{(k+2)^3}{2\pi^2}\geq\frac{343}{2\pi^2}>17$.
Since $\lambda_{\GNS}\geq\frac{8}{9}$ and $\Upsilon$ is decreasing by
\eqref{eq:upsilon-limits}, we obtain
\[
\frac{\alpha_{\MLSI}}{\lambda_{\GNS}}
\leq\frac{9}{8}\,\Upsilon(17)<0.913.
\]

For $k=4$, the Jones index is $12$. The eigenvalues of $\cL$ on
the five summands, in the order $j=0,\ldots,4$, are
\[
0,\qquad 1,\qquad \frac{91}{100},\qquad 1,\qquad \frac{24}{25}.
\]
Thus $\lambda_{\GNS}=\frac{91}{100}$. Substituting this value and $c=\frac{3}{5}$ into
the preceding bounds gives
\[
\frac{6}{13}
\leq\frac{\alpha_{\CMLSI}}{\lambda_{\GNS}}
\leq\frac{\alpha_{\MLSI}}{\lambda_{\GNS}}
\leq\frac{100}{91}\,\Upsilon(12)<0.927.
\]
\end{proof}

\subsection{Compact quantum groups}
We now turn to a family of reducible finite-index inclusions of type
\(\mathrm{II}_1\) factors with infinite depth.
At index \(8\), Theorem~\ref{thm:zero-cmlsi-indices} gives a reducible
finite-index inclusion of finite factors admitting a semigroup with
\(\alpha_{\CMLSI}=0\). The first member of the family below has the same index and carries a semigroup
with \(\lambda_{\GNS}=1\) and \(\alpha_{\CMLSI}\geq\frac{1}{2}\).
Let $k\geq2$, and let $H_k^+$ be the quantum automorphism group
of the graph consisting of $k$ disjoint edges. Identify
$\mathbb C^{2k}$ with the functions on the vertices and
$\mathbb C^k$ with the functions that are constant on each edge.
Following \cite[Definition~1.3]{Banica2018}, we use the opposite
coproduct for the minimal coaction on $\mathcal P=L(\mathbb F_\infty)$,
which exists by \cite[Theorem~3.6(d)]{Vaes2005}. Flipping the two
output factors gives a right coaction $\beta$ of $H_k^+$ on $\mathcal P$.
For the natural left coaction $\alpha$ on the vertex or edge algebra $A$,
we write $(\mathcal P\bar\otimes A)^{H_k^+}$ for the algebra of elements
$X\in\mathcal P\bar\otimes A$ satisfying
$(\beta\otimes\mathrm{id}_A)(X)=(\mathrm{id}_{\mathcal P}\otimes\alpha)(X)$.
With this convention, the fixed-point inclusions are
\[
\cN=\mathcal P^{H_k^+}
\subset
\mathcal B=(\mathcal P\bar\otimes\mathbb C^k)^{H_k^+}
\subset
\cM_0=(\mathcal P\bar\otimes\mathbb C^{2k})^{H_k^+}.
\]
The simultaneous interchange of the two endpoints of each edge
commutes with the action of $H_k^+$
\cite[Proposition~5.3]{BBC2007}. It induces a trace-preserving
involution $\theta$ on $\cM_0$ with $\cM_0^\theta=\mathcal B$.

\begin{proposition}\label{prop:hyperoctahedral-cmlsi}
Let $\cM=\cM_0\rtimes_\theta\mathbb Z_2$, and let $u$ be the
canonical self-adjoint unitary implementing $\theta$. This gives a
reducible finite-index inclusion $\cN\subset\cM$ of type $\mathrm{II}_1$
factors with infinite depth and
\[
[\cM:\cN]=4k,
\qquad
\cN'\cap\cM=\mathbb C1+\mathbb Cu\cong\mathbb C^2.
\]
The generator
\[
\cL=(\mathrm{id}-\bE_{\cN})+(\mathrm{id}-\operatorname{Ad}_u)
\]
defines a trace-preserving $\cN$-$\cN$ bimodule quantum Markov
semigroup with $\operatorname{Fix}(\Phi)=\cN$ and $\lambda_{\GNS}=1$.
Moreover,
\[
\frac{1}{2}
\leq\frac{\alpha_{\CMLSI}}{\lambda_{\GNS}}
\leq\frac{\alpha_{\MLSI}}{\lambda_{\GNS}}
\leq\Upsilon(2k)<1.
\]
In particular, both ratios converge to $\frac{1}{2}$ as $k\to\infty$.
\end{proposition}

\begin{proof}
The classical hyperoctahedral subgroup acts transitively on the
vertices and on the edges. The fixed-point construction
\cite[Theorems~1.7 and~3.8]{Banica2018} therefore gives
\[
[\mathcal B:\cN]=k,\qquad
[\cM_0:\mathcal B]=2,\qquad
\cN'\cap\cM_0=\mathbb C1.
\]
Since $\theta$ fixes $\mathcal B$ pointwise, any unitary in
$\cM_0$ implementing $\theta$ would belong to
$\mathcal B'\cap\cM_0\subset\cN'\cap\cM_0=\mathbb C1$.
As $\mathcal B\neq\cM_0$, the automorphism $\theta$ is outer.
Thus $\cM$ is a type $\mathrm{II}_1$ factor and
$[\cM:\cN]=2[\cM_0:\cN]=4k$.

Every element of $\cM$ has the form $a+bu$ with $a,b\in\cM_0$.
Since $u$ commutes with $\cN$, we have $a+bu\in\cN'\cap\cM$
if and only if $a,b\in\cN'\cap\cM_0=\mathbb C1$. Hence
$\cN'\cap\cM=\mathbb C1+\mathbb Cu$.

To see that the inclusion has infinite depth, let $v$ be the
permutation representation of $H_k^+$ on the vertices.
By \cite[Theorem~5.7]{Banica2018}, the even box spaces for
$\cN\subset\cM_0$ are
$\operatorname{End}_{H_k^+}(v^{\otimes n})$, $n\geq1$.
The entries of $v$ generate the infinite-dimensional algebra
$C(H_k^+)$ \cite[Section~5]{BBC2007}, so infinitely many inequivalent
irreducible representations occur among the tensor powers of $v$.
The constant functions on the vertices span a trivial subrepresentation
of $v$. Thus every irreducible summand of $v^{\otimes n}$ also occurs
in $v^{\otimes(n+1)}$. The dimension of the center of
$\operatorname{End}_{H_k^+}(v^{\otimes n})$ equals the number of
inequivalent irreducible summands of $v^{\otimes n}$ and is therefore
unbounded as $n$ varies.
It follows that $\cN\subset\cM_0$ has infinite depth.
Since $L^2(\cM_0)$ is a direct summand of $L^2(\cM)$ as an
$\cN$-$\cN$ bimodule, each of its tensor powers over $\cN$ embeds in
the corresponding tensor power of $L^2(\cM)$. Hence $\cN\subset\cM$
also has infinite depth.

Let $\mathcal A=\{u\}'\cap\cM$. Since $u^2=1$, we have
\[
\bE_{\mathcal A}=\frac{\mathrm{id}+\operatorname{Ad}_u}{2},
\qquad
\cL=(\mathrm{id}-\bE_{\cN})+2(\mathrm{id}-\bE_{\mathcal A}).
\]
Since $\cN\subset\mathcal A$, the tower property gives
$\bE_{\cN}\bE_{\mathcal A}=\bE_{\mathcal A}\bE_{\cN}=\bE_{\cN}$.
Exponentiating the two commuting summands gives
\[
\Phi_t=e^{-t\cL}
=e^{-3t}\mathrm{id}
+(e^{-t}-e^{-3t})\bE_{\mathcal A}
+(1-e^{-t})\bE_{\cN}.
\]
Hence each $\Phi_t$ is a trace-preserving self-adjoint
$\cN$-$\cN$ bimodule quantum channel. The generator acts by
$0$, $1$, and $3$ on
\[
L^2(\cN),\qquad
L^2(\mathcal A)\ominus L^2(\cN),\qquad
L^2(\cM)\ominus L^2(\mathcal A),
\]
respectively. The middle space contains $u$, since $\bE_{\cN}(u)=0$.
Consequently, $\operatorname{Fix}(\Phi)=\cN$ and $\lambda_{\GNS}=1$.

For the CMLSI lower bound, fix a finite tracial auxiliary algebra and
suppress the amplification. Given a state density $\rho$, set
$\sigma=\bE_{\cN}\rho$. Joint convexity and data processing for
$\bE_{\mathcal A}$ give
\[
\begin{aligned}
H(\Phi_t(\rho)\Vert\sigma)
\leq e^{-3t}H(\rho\Vert\sigma)
+(e^{-t}-e^{-3t})H(\bE_{\mathcal A}\rho\Vert\sigma)\leq e^{-t}H(\rho\Vert\sigma).
\end{aligned}
\]
Thus $\alpha_{\CMLSI}\geq\frac{1}{2}$.

For the MLSI upper bound, choose a projection $p\in\mathcal B$ such
that $\bE_{\cN}(p)=k^{-1}1$, using $[\mathcal B:\cN]=k$
\cite[discussion following Theorem~3.1]{GJL2020IJM}.
The spectral projection $\frac{1+u}{2}$ belongs to $\cN'\cap\cM$.
Since $\theta(p)=p$, the projection $p$ commutes with $u$. Thus
\[
p_0=p\,\frac{1+u}{2}
\]
is a projection in $\mathcal A$. The conditional expectation
from $\cM$ onto $\cM_0$ sends $a+bu$ to $a$. Hence
\[
\bE_{\cN}(p_0)=\frac{1}{2k}1,
\qquad
\cL(p_0)=p_0-\frac{1}{2k}1.
\]
Applying \eqref{eq:examples-projection-test} to $p_0$ with $q=\frac{1}{2k}$ gives
$\alpha_{\MLSI}\leq\Upsilon(2k)<1$. Both ratios therefore tend to
$\frac{1}{2}$ by \eqref{eq:upsilon-limits}.
\end{proof}

For $k=2$, this inclusion has Jones index $8$ and infinite depth, and
\[
\frac{1}{2}
\leq\frac{\alpha_{\CMLSI}}{\lambda_{\GNS}}
\leq\frac{\alpha_{\MLSI}}{\lambda_{\GNS}}
\leq\Upsilon(4)
=\frac{\log3}{4\log\!\left(\frac{4}{3}\right)}
<0.955.
\]

\section*{Declaration of generative AI use}

During the preparation of this work, the authors used generative AI
tools to improve the language and readability of the manuscript and
to assist with developing and checking mathematical arguments.
The authors reviewed and revised the AI-assisted content and verified
the mathematical statements and proofs.
The authors take full responsibility for the accuracy and integrity
of the manuscript.

\bibliographystyle{abbrv}
\bibliography{CMLSI}

\end{document}